\documentclass[12pt,a4paper]{article}

\usepackage[T1]{fontenc}
\usepackage[utf8]{inputenc}
\usepackage{lmodern}
\usepackage{amsmath, amssymb, amsfonts, amsthm, mathtools}
\usepackage{latexsym}
\usepackage{color, xcolor}
\usepackage{graphicx, subfig, float}
\usepackage{arydshln, stmaryrd, mathrsfs}
\usepackage{enumerate, enumitem, booktabs, microtype}
\usepackage[normalem]{ulem}
\usepackage{url}
\usepackage{epsfig}
\usepackage{cite}

\usepackage{tikz}
\usetikzlibrary{positioning, decorations.markings}
\tikzstyle{vertex}=[circle, draw, inner sep=0pt, minimum size=6pt]
\tikzstyle{directed}=[postaction={decorate,
	decoration={markings,mark=at position 0.3 with {\arrow{stealth}}}
}]

\usepackage[hidelinks]{hyperref}
\hypersetup{
    colorlinks=false,
    linkbordercolor={1 0 0},
    pdfborder={0 0 1},
    pdftitle={Perfect state transfer in oriented abelian Cayley graphs},
    pdfsubject={Characters, connection sets, and matrix bounds}
}

\newtheorem{theorem}{Theorem}[section]
\newtheorem{lemma}[theorem]{Lemma}
\newtheorem{proposition}[theorem]{Proposition}
\newtheorem{corollary}[theorem]{Corollary}
\theoremstyle{definition}

\newtheorem{example}[theorem]{Example}
\theoremstyle{remark}

\newcommand{\Cay}{\operatorname{Cay}}

\newcommand{\Z}{\mathbb Z}
\newcommand{\Q}{\mathbb Q}

\newcommand{\ii}{\mathrm i}

\newcommand{\ee}{\mathbf e}
\newcommand{\Ghat}{\widehat G}

\newcommand{\ord}{\operatorname{ord}}

\setlist[enumerate]{label=\textup{(\roman*)},leftmargin=2.1em}

\long\def\delete#1{}

\numberwithin{equation}{section}
\allowdisplaybreaks
\title{Perfect state transfer in oriented abelian Cayley graphs}

\author{Ming Jiang$^{a,b}$,~Xiaogang Liu$^{a,b,}$\thanks{Supported by the National Natural Science Foundation of China (No. 12371358).}~$^,$\thanks{ Corresponding author. Email addresses: mjiang@mail.nwpu.edu.cn, xiaogliu@nwpu.edu.cn,
jingwang\_math@snnu.edu.cn}~,~Jing Wang$^{c}$
\\[2mm]
{\small $^a$School of Mathematics and Statistics,}\\[-0.8ex]
{\small Northwestern Polytechnical University, Xi'an, Shaanxi 710072, P.R.~China}\\
{\small $^b$Xi'an-Budapest Joint Research Center for Combinatorics,}\\[-0.8ex]
{\small Northwestern Polytechnical University, Xi'an, Shaanxi 710129, P.R. China}\\
{\small $^c$School of Mathematics and Statistics,}\\[-0.8ex]
{\small Shaanxi Normal University, Xi'an, Shaanxi 710119, P.R. China} 
}
\date{}

\begin{document}
\maketitle
\begin{abstract}
In this paper, we investigate perfect state transfer (PST) on oriented Cayley graphs over finite abelian groups. First, we establish foundational results showing that if an oriented Cayley graph over an abelian group admits PST from 0 to an element of order $\ell$, then the spectrum of the skew-adjacency matrix lies in $\ii\sqrt{\Delta}\Z$, with $(\Delta,\ell) \in \{(1,2),(1,4),(2,2),(3,3)\}$. By decomposing the connection set into a union of fibres and using the Sylow decomposition of abelian groups, we derive necessary conditions on the connection set for the existence of PST and obtain explicit expressions for the spectral coefficients. We then provide a necessary and sufficient condition for PST in such graphs, proving in particular that the existence of PST implies that of PST on the Cayley graph on the central fibre. Furthermore, we characterize the fibre subsets of three classes of oriented Cayley graphs admitting PST. Finally, we determine which groups can generate connected oriented Cayley graphs admitting PST.

	\smallskip
	

\end{abstract}

\section{Introduction}
Quantum state transfer is a fundamental phenomenon in quantum information processing, with wide applications in quantum computing and quantum algorithms. The time evolution of quantum states in a quantum network can be described by \emph{continuous-time quantum walks} on graphs \cite{Christandl2004}. Let $|\psi(\tau)\rangle$ denote the state of the quantum network at time $\tau$ and $H$ the Hamiltonian governing its evolution. The evolution of the quantum system is described by the Schrödinger equation
\begin{equation}\label{eq:schrodinger}
\mathrm{i}\frac{d}{d\tau}|\psi(\tau)\rangle = H|\psi(\tau)\rangle,
\end{equation}
where $\mathrm{i} = \sqrt{-1}$. Let $\Gamma$ denote the underlying graph of the quantum network. Corresponding to different quantum spin models, we take the associated graph matrix as the Hamiltonian $H$, such as the \emph{adjacency matrix $A_\Gamma$}, \emph{the Laplacian matrix $L_\Gamma$}, or \emph{the signless Laplacian matrix $Q_\Gamma$}. Then from \eqref{eq:schrodinger}, the \emph{transition matrix} of continuous-time quantum walks on $\Gamma$ is given by
$$
U(\tau) = e^{-\mathrm{i}H\tau}.
$$
For each $u\in V(\Gamma)$, let $\ee_u$ denote the characteristic vector corresponding to $u$. For two distinct vertices $u$ and $v$, if there exists a time $\tau$ and a complex number $\gamma$ with $|\gamma| = 1$ such that
\begin{equation}\label{eq:evolution}
U(\tau)\ee_u=\gamma\ee_v,
\end{equation}
then we say that $\Gamma$ admits \emph{perfect state transfer} (short for PST) from $u$ to $v$ at time $\tau$.

Over the past two decades, state transfer on undirected graphs associated with the adjacency matrix has been extensively studied \cite{God2012, Basi2013, Basi2009, Cao2021, Cheung2011, Tan2019,Coutinho2015,Pal2016, Ack2017, Ang}. In 2010, Kay showed that a vertex can be paired in PST with at most one other vertex for undirected graphs with real symmetric adjacency matrix \cite{Kay}. However, this is not the case for oriented graphs, whose adjacency matrix is skew-symmetric.

In 2014, Cameron et al. observed that in oriented graphs with complex Hermitian adjacency matrices, PST can occur from one vertex to multiple other vertices at different times. They introduced the notion of \emph{universal perfect state transfer} (short for UPST): PST occurs between every pair of vertices in the graph at some time \cite{Came2014}.
In 2017, Connelly et al. further provided an algebraic characterization of UPST and constructed noncirculant examples \cite{Conn2017}.
In 2020, Godsil and Lato systematically investigated PST on oriented graphs by adopting the real skew-symmetric adjacency matrix $A_\Gamma$, with the Hamiltonian chosen as $\mathrm{i}A_\Gamma$ \cite{God2020}.

Let $\Gamma$ be a simple graph with vertex set $V(\Gamma)$ and edge set $E(\Gamma)$. If $(u,v) \in E(\Gamma)$ implies that $(v,u) \notin E(\Gamma)$ for any distinct vertices $u, v \in V(\Gamma)$, then $\Gamma$ is called an \emph{oriented graph}. The adjacency matrix $A_\Gamma$ of $\Gamma$ is a square matrix of order $|V(\Gamma)|$, where the $(u,v)$-entry is 1 if $(u,v) \in E(\Gamma)$, is $-1$ if $(v,u) \in E(\Gamma)$, and is $0$ otherwise. Hence $A_\Gamma$ is a skew-symmetric matrix. The transition matrix of the continuous-time quantum walk on $\Gamma$ with respect to $\mathrm{i}A_{\Gamma}$ is given by
\begin{equation}\label{transM}
U(\tau) = \exp\bigl(-\mathrm{i}(\mathrm{i}A_{\Gamma})\tau\bigr) = \exp(A_{\Gamma}\tau), \quad \tau \in \mathbb{R}, \ \mathrm{i} = \sqrt{-1}.
\end{equation}
It follows that $U(\tau)$ is always a real matrix. Hence, if PST occurs from $u$ to $v$, then \eqref{eq:evolution} yields that
$$
U(\tau)\ee_u=\pm\ee_v.
$$
In particular, if
$$
U(\tau)\ee_u=\pm\ee_u,
$$
then we say that $u$ is \emph{periodic} at time $\tau$.

Godsil and Lato relaxed the definition of UPST and proposed the concept of \emph{multiple state transfer} (short for MST): there exists a vertex subset $S \subseteq V(\Gamma)$ with $|S|\ge3$ such that $\Gamma$ admits PST between every pair of distinct vertices in $S$, and they provided a spectral characterization for this property. While oriented graphs admit multiple state transfer, they also exhibit a phenomenon absent in the undirected setting: \emph{zero transfer}.
In 2023, Chaves, Chagas and Coutinho proved that in a connected oriented graph, there can exist two vertices $u$ and $v$ such that
$$
(\ee_u)^{\top}U(\tau)\ee_v=0,
$$
for all times $\tau$ (where $\top$ denotes the transpose), and further characterized several families of oriented cycles that admit zero transfer \cite{Chaves}.
In 2024, Chen et al. exploited the Hamiltonians of bipartite walks on paths to generate weighted oriented complete graphs exhibiting UPST, thereby providing a constructive bridge from discrete bipartite walk models to continuous-time quantum walks on oriented graphs \cite{Chen2024}.
In 2024, Song characterized PST and MST on integral oriented circulants \cite{song}.
In 2025, Acuaviva et al. proved a conjecture of Cameron et al. that only the oriented 3-cycle and the oriented edge admit UPST and constructed infinite families of oriented graphs with MST on a subset of size four \cite{Acuaviva2023}.

Recently, Chan et al. studied PST and MST on oriented normal Cayley graphs, constructing multiple examples from abelian to nonsolvable groups and characterizing the conditions for the existence of PST. However, in the abelian case, the finer algebraic criteria afforded by the group algebra structure have not been systematically developed \cite{CPRS}. 

In this paper, we study the PST problem for oriented Cayley graphs over finite abelian groups. In Section~\ref{sec:spectral}, we establish foundational results on the existence of PST in oriented Cayley graphs over finite abelian groups, proving that if such a graph admits PST on a cyclic subgroup generated by an element $z$ of order $\ell$, then its spectrum lies in $\ii\sqrt{\Delta}\Z$, where
$$
(\Delta,\ell)\in\{(1,2),(1,4),(2,2),(3,3)\}.
$$\
In Section~\ref{sec:counts}, we decompose the connection set into a union of fibres. Using the Sylow decomposition of finite abelian groups, we then derive necessary conditions on the connection set for the existence of PST, together with expressions for the spectral coefficients. In Section~\ref{sec:criterion}, we give a necessary and sufficient condition for PST in oriented Cayley graphs over finite abelian groups. In particular, we prove that if such a graph admits PST, then its central fibre subgraph also admits PST, and we construct examples. In Section~\ref{fibre-sum}, we first describe the scalar orbits that can occur in each fibre under the spectral assumption, and then derive a fibre-sum criterion for the three spectral cases of oriented Cayley graphs admitting PST. In Section~\ref{sec:existence}, we determine which groups can generate connected oriented Cayley graphs admitting PST.

\section{Preliminaries}\label{sec:spectral}
Let $G$ be a finite abelian group, written additively with identity $0$. Set $N=|G|$ and let $n=\mathrm{Exp}(G)$ be the exponent of $G$. Write
$$
 \widehat G=\operatorname{Hom}(G,\mathbb C^{\times})
$$
for its character group. Its identity is the trivial character $\chi_0(x)=1$ for all $x\in G$. For every positive integer $m$, put $\zeta_m=e^{2\pi\mathrm{i}/m}$. Since $nx=0$ for every $x\in G$,
$$
 \chi(x)^n=\chi(nx)=1
 \quad(\chi\in\widehat G,\ x\in G).
$$
Thus all character values are $n$th roots of unity.  We use the standard facts that $|\widehat G|=N$ and that characters separate the elements of $G$.

Given a function $f:G\longrightarrow\mathbb C$, the Cayley color graph $\operatorname{Cay}(G,f)$ has vertex set $G$ and color function
$$
 c(x,y)=f(y-x).
$$
Its adjacency matrix $A_f$ is given by
$$
A_f=\bigl(f(y-x)\bigr)_{x,y\in G}.
$$

Let $\emptyset\ne S\subseteq G\setminus\{0\}$ satisfy $S\cap(-S)=\emptyset$. The adjacency matrix $A_\Gamma$ of the oriented Cayley graph $\Gamma=\operatorname{Cay}(G,S)$ is given by
$$
 [A_\Gamma]_{x,y}=\begin{cases}
 1,&y-x\in S,\\
 -1,&x-y\in S,\\
 0,&\text{otherwise}.
 \end{cases}
$$
That is exactly the adjacency matrix $A_f$ corresponding to the function
\begin{equation}\label{fs-s}
 f=\mathbf1_S-\mathbf1_{-S}.
\end{equation}
Define the translation matrix $T_z$ by its $(x,y)$-entry
$$
 [T_z]_{x,y}=\begin{cases}
 1,&x=y+z,\\
 0,&x\ne y+z.
 \end{cases}
$$
Then we have
$$
 T_zT_w=T_{z+w},\qquad T_z^{-1}=T_{-z}=T_z^T,\qquad T_z\ee_x=\ee_{x+z}.
$$
For fixed $x,y$, the entry $[T_{-u}]_{x,y}$ is nonzero if and only if $u=y-x$. Therefore
$$
\left[\sum_{u\in G}f(u)T_{-u}\right]_{x,y}=f(y-x)= [A_\Gamma]_{x,y},
$$
which proves
\begin{equation}\label{eq:babai-translation-expansion}
  A_\Gamma=\sum_{u\in G}f(u)T_{-u}=\sum_{s\in S}(T_{-s}-T_s).
\end{equation}

For each $\chi\in\widehat G$, define
\begin{equation}\label{eq:babai-eigenpairs}
 p_\chi=\frac{1}{\sqrt N}\bigl(\chi(x)\bigr)_{x\in G}.
\end{equation}
The vectors $p_\chi$ indexed by $\chi\in\widehat G$ form an orthonormal basis of $\mathbb C^G$. For every $x\in G$,
\begin{equation}\label{TZP}
 [T_zp_\chi]_x
 =[p_\chi]_{x-z}
 =\frac{\chi(x-z)}{\sqrt N}
 =\overline{\chi(z)}[p_\chi]_x.
\end{equation}

By \cite[Corollary 3.2]{Babai1979}, the eigenvalues of $A_\Gamma$ associated with $p_\chi$ are given by
\begin{equation}\label{eq:babai-skew-eigenvalues}
 \begin{aligned}
 \theta_\chi
 &=\sum_{u\in G}f(u)\chi(u)\\
 &=\sum_{s\in S}\chi(s)-\sum_{s\in S}\chi(-s)\\
 &=\sum_{s\in S}\left(\chi(s)-\overline{\chi(s)}\right).
 \end{aligned}
\end{equation}
Then by \eqref{eq:babai-translation-expansion} and \eqref{TZP}, we have
$$
[A_\Gamma p_\chi]_x=\sum_{s\in S}\left([T_{-s}p_\chi]_x-[T_sp_\chi]_x\right)=\sum_{s\in S}\left(\chi(s)-\overline{\chi(s)}\right)[p_\chi]_x=\theta_\chi [p_\chi]_x.
$$
Thus, $A_\Gamma p_\chi=\theta_\chi p_\chi$, which implies $A_\Gamma^j p_\chi=\theta_\chi^jp_\chi$ for all $j\ge0$. Combining this with \eqref{transM}, we have
\begin{equation}\label{eq:common}
 U(\tau)p_\chi
 =\sum_{j=0}^{\infty}\frac{\tau^j}{j!}A_\Gamma^jp_\chi
 =\left(\sum_{j=0}^{\infty}\frac{\tau^j\theta_\chi^j}{j!}\right)p_\chi
 =e^{\tau\theta_\chi}p_\chi.
\end{equation}
Let $*^H$ denote the conjugate transpose of $*$. For each $\chi \in \Ghat$, the eigenprojector associated with $\theta_\chi$ is given by
\begin{equation}\label{Echi}
E_{\theta_\chi}= p_\chi p_\chi^H.
\end{equation}
Since the character vectors form an orthonormal basis, we have
$$
 A_\Gamma=\sum_{\chi\in\widehat G}\theta_\chi E_{\theta_\chi},
 \qquad
 U(\tau)=\sum_{\chi\in\widehat G}e^{\tau\theta_\chi}E_{\theta_\chi}.
$$

\begin{proposition}\label{prop:phase}
Let $\Gamma=\operatorname{Cay}(G,S)$ be an oriented Cayley graph over a finite abelian group $G$. For two distinct vertices $a$ and $b$, $\Gamma$ admits PST from $a$ to $b$ if and only if there exists a time $\tau>0$ such that
\begin{equation}\label{eq:phase}
U(\tau)=T_{b-a},\qquad \overline{\chi(b-a)}=e^{\tau\theta_\chi} \quad(\chi\in\Ghat).
\end{equation}
\end{proposition}

\begin{proof}
Suppose that
$$
U(\tau)\mathbf e_a=\gamma\mathbf e_b,
\qquad |\gamma|=1,
$$
and set $z=b-a$. Note that the translation matrices commute. By \eqref{eq:babai-translation-expansion}, $T_x$ commutes with $A_\Gamma$ and hence with $U(\tau)$ for every $x\in G$. Consequently, for each $g\in G$,
$$
\begin{aligned}
U(\tau)\mathbf e_g
&=U(\tau)T_{g-a}\mathbf e_a\\
&=T_{g-a}U(\tau)\mathbf e_a\\
&=\gamma\mathbf e_{b+g-a}\\
&=\gamma\mathbf e_{g+z}
=\gamma T_z\mathbf e_g.
\end{aligned}
$$
It follows that $U(\tau)=\gamma T_z$.

Let $\mathbf1$ be the all-ones column vector. For every $x\in G$,
$$
 (A_\Gamma\mathbf1)_x
 =\sum_{y\in G}f(y-x)
 =\sum_{u\in G}f(u)
 =|S|-|-S|=0.
$$
Thus $A_\Gamma\mathbf1=\mathbf0$. Therefore,
$$
\mathbf1=U(\tau)\mathbf1
=\gamma T_z\mathbf1
=\gamma\mathbf1.
$$
Hence $\gamma=1$, proving that $U(\tau)=T_z$. Note that the character vectors $p_\chi$ are nonzero vectors for each $\chi\in\Ghat$. It follows from \eqref{TZP} and \eqref{eq:common} that for each $\chi\in\Ghat$, we get
$$
\overline{\chi(b-a)}=e^{\tau\theta_\chi}.
$$

Conversely, suppose there exists a time $\tau>0$ such that
$$
U(\tau)=T_{b-a}, \qquad \overline{\chi(b-a)}=e^{\tau\theta_\chi}\quad(\chi\in\Ghat).
$$
In particular,
$$
U(\tau)\mathbf e_a=T_{b-a}\mathbf e_a=\mathbf e_b,
$$
which means that $\Gamma$ admits PST from $a$ to $b$. This completes the proof.

\end{proof}

\begin{corollary}\label{cor:pst-periodicity}
Let $\Gamma=\operatorname{Cay}(G,S)$ be an oriented Cayley graph over a finite abelian group $G$. If $\Gamma$ admits PST from $a$ to $b$ at time $\tau$, then $\Gamma$ is periodic. More precisely, if $z=b-a$ and $\ell=\operatorname{ord}(z)$, then
$$
U(\ell\tau)=I.
$$
\end{corollary}
\begin{proof}
By Proposition~\ref{prop:phase}, we have $U(\tau)=T_z$. Since $\ell z=0$, it follows that
$$
U(\ell\tau)=U(\tau)^\ell=T_z^\ell=T_{\ell z}=T_0=I.
$$
Thus $\Gamma$ is periodic at time $\ell\tau$.
\end{proof}



\begin{lemma} \emph{(See  \cite[Theorem~6.1] {God2020})} \label{periodicity}
Let $\Gamma$ be a connected oriented graph with at least two vertices. Then the following are equivalent:
\begin{itemize}
    \item[\rm (i)] The vertex $a$ is periodic.
    \item[\rm (ii)] For any two eigenvalues $\theta_r, \theta_s \in \Phi_a$ and $\theta_s \neq 0$, the ratio $\frac{\theta_r}{\theta_s}$ is rational.
    \item[\rm (iii)] There exists a square-free positive integer $\Delta$ such that all eigenvalues in $\Phi_a$ are in $\mathbb{Z}(\sqrt{-\Delta})$.
\end{itemize}
\end{lemma}

Consider an oriented graph $\Gamma=\mathrm{Cay}(G,S)$ over a finite abelian group $G$.  Let $u\in G$. For every eigenvalue $\theta_{\chi}$ of $\mathrm{Cay}(G,S)$ where $\chi\in\Ghat$, by \eqref{Echi}, we have
$$
[E_{\theta_{\chi}}]_{u,u}=\frac{1}{|G|}\neq 0.
$$
Consequently,
\begin{equation}\label{Phi}
\Phi_u=\{\theta_\chi:\chi\in\widehat G\}.
\end{equation}

Let $X$ be the connected component of $\Gamma$ containing $u$. The vertex $u$ is periodic in $\Gamma$ if and only if it is periodic in $X$. Since all components of $\Gamma$ are copies of $X$, by Lemma \ref{periodicity}, we have the following lemma.

\begin{lemma}\label{lem:spectral-periodicity}
The oriented graph $\Gamma=\mathrm{Cay}(G,S)$ is periodic if and only if there is a positive square-free integer $\Delta$ such that
\begin{equation}\label{eq:modular-square-root-spectrum}
 \theta_\chi=\ii\sqrt\Delta\,\eta_\chi,
 \qquad \eta_\chi\in\Z
 \quad(\chi\in\Ghat).
\end{equation}
\end{lemma}

Thus, if $\mathrm{Cay}(G,S)$ is periodic, then by Lemma \ref{lem:spectral-periodicity}, we set
\begin{equation}\label{gnchi}
g=\gcd\{|\eta_\chi | |\chi\in\Ghat\}.
\end{equation}
From Lemma 6.2 in \cite{God2020}, the minimal periodic time of $\mathrm{Cay}(G,S)$ is given by
$$
T=\frac{2\pi}{g\sqrt \Delta}.
$$

The following theorem provides a normalized character criterion for finite abelian groups, extending the formulation in \cite[Theorem~3.3]{CPRS}.

\begin{theorem}\label{thm:times}
The oriented Cayley graph $\Gamma=\mathrm{Cay}(G,S)$ admits PST if and only if $\Gamma$ is periodic and there exists an element $w$ of order $\ell~(\ell>1)$ such that for each $\chi\in\Ghat$,
\begin{equation}\label{eq:normalized}
 \chi(w)=\zeta_\ell^{\eta_\chi/g}.
\end{equation}
\end{theorem}
\begin{proof}
By Corollary \ref{cor:pst-periodicity} and Lemma \ref{lem:spectral-periodicity}, if $\Gamma$ admits PST from $0$ to $z\ne0$ at time $\tau_0$, then \eqref{eq:modular-square-root-spectrum} holds and the minimal periodic time of $\Gamma$ is
$$
T=\frac{2\pi}{g\sqrt \Delta}.
$$
By \eqref{eq:phase}, for each $\chi\in\widehat G$, we have
\begin{equation}\label{phase}
 e^{\tau_0\theta_\chi} =\overline{\chi(z)}.
\end{equation}
Let $\ell=\operatorname{ord}(z)$. By Proposition~\ref{prop:phase}, we have $U(\tau_0)=T_z$ and $U(\ell\tau_0)=T_{\ell z}=I$. Hence, $\ell\tau_0=rT$ for some positive integer $r$. It follows that
$$
\tau_0=\frac{2\pi r}{\ell g\sqrt \Delta}.
$$

Now we claim that $\gcd(r,\ell)=1$. If $d=\gcd(r,\ell)>1$, then
$$
T_z^{\ell/d}
=U\!\left(\frac{\ell}{d}\tau_0\right)
=U\!\left(\frac{r}{d}T\right)
=I,
$$
contrary to $\operatorname{ord}(T_z)=\ell$.

Choose an integer $j$ such that $jr\equiv1\pmod \ell$, and set $w=-jz$. Then $\operatorname{ord}(w)=\ell$. For every $\chi\in\widehat G$, by \eqref{eq:modular-square-root-spectrum} and \eqref{phase}, we have
$$
\begin{aligned}
\chi(w)
&=\chi(-z)^j\\
&=e^{j\tau_0\theta_\chi}\\
&=\exp\left(j\frac{2\pi r}{\ell g\sqrt{\Delta}}\, \ii\sqrt{\Delta}\,\eta_\chi\right)\\
&=\exp\left(\frac{2\pi i}{\ell}\frac{jr\eta_\chi}{g}\right)\\
&=\zeta_\ell^{jr\eta_\chi/g}\\
&=\zeta_\ell^{\eta_\chi/g}~~(\text{since}~~rj\equiv1\pmod \ell) .
\end{aligned}
$$

Conversely, suppose that \eqref{eq:modular-square-root-spectrum} and \eqref{eq:normalized} hold for some $w\in G$ of order $\ell~(\ell>1)$. Set
$$
 \tau_0=\frac{2\pi}{\ell g\sqrt \Delta}>0.
$$
For every $\chi\in\widehat G$,
$$
 \begin{aligned}
 e^{\tau_0\theta_\chi}=\exp\left(\frac{2\pi\ii}{\ell}\frac{\eta_\chi}{g}\right)=\zeta_\ell^{\,\eta_\chi/g}=\chi(w)=\overline{\chi(-w)}.
 \end{aligned}
$$
Then by \eqref{eq:phase}, we get
$$
 U(\tau_0)\ee_0=\ee_{-w},
$$
proving sufficiency.
\end{proof}

\begin{lemma}\label{lem:g-divides}
Let $\Gamma=\operatorname{Cay}(G,S)$ be an oriented Cayley graph over a finite abelian group $G$ with $S \neq \emptyset$ and $N=|G|$. If $\Gamma$ is periodic, then $g\mid N$, where $g$ is as defined in \eqref{gnchi}.
\end{lemma}
\begin{proof}
By Lemma \ref{lem:spectral-periodicity} and \eqref{eq:babai-skew-eigenvalues}, if $\Gamma$ is periodic, then for any $\chi\in \widehat G$, we have
$$
\theta_\chi=\sum_{x\in G}f(x)\chi(x)=\ii\sqrt \Delta\,\eta_\chi.
$$
Since $\Gamma$ is oriented, we have $S\cap(-S)=\emptyset$. Then for any $s\in S$, by \eqref{fs-s} we have $f(s)=1$.

By character orthogonality,
$$
 \sum_{\chi\in\widehat G}\chi(x)\overline{\chi(s)}
 =\sum_{\chi\in\widehat G}\chi(x-s)
 =\begin{cases}
 N,&x=s,\\
 0,&x\ne s.
 \end{cases}
$$
Consequently,
\begin{equation}\label{thetachisum}
 \begin{aligned}
 \sum_{\chi\in\widehat G}\theta_\chi\overline{\chi(s)}
 &=\sum_{\chi\in\widehat G}\left(\sum_{x\in G}f(x)\chi(x)\right)\overline{\chi(s)}\\
 &=\sum_{x\in G}f(x)\sum_{\chi\in\widehat G}\chi(x)\overline{\chi(s)}\\
 &=Nf(s)\\
 &=N.
 \end{aligned}
\end{equation}
Note that $S \neq \emptyset$. In particular, the eigenvalues are not all zero. Hence
$$
g=\gcd\{|\eta_\chi | |\chi\in\Ghat\}>0.
$$
Substituting $\theta_\chi=\ii\sqrt \Delta\,\eta_\chi$ into \eqref{thetachisum}, we obtain
\begin{equation}\label{Fourier}
 \frac{N}{g}=\ii\sqrt \Delta\sum_{\chi\in\widehat G}\frac{\eta_\chi}{g}\overline{\chi(s)}.
\end{equation}

For every $\chi\in\widehat G$, the number $\eta_\chi/g$ is an integer. Moreover, $\overline{\chi(s)}$ and $\ii\sqrt \Delta$ are algebraic integers. Then \eqref{Fourier} implies that $N/g$
is an algebraic integer. Note that $N/g$ is rational, and hence an integer. This completes the proof.
\end{proof}

The next lemma follows from  \cite[Theorem 4.1 and the proof of Corollary 2.3]{CPRS}.

\begin{lemma}\label{lem:chan-transfer}
Let $\Gamma=\Cay(G,S)$ be an oriented Cayley graph over a finite abelian group $G$. If $\Gamma$ admits PST from $0$ to $z$, then $\ord(z)=\ell$ is $2$, $3$, or $4$. Moreover, all eigenvalues of $\Gamma$ belong to $\ii\sqrt{3}\mathbb Z$ when $\ell=3$, and to $\ii\mathbb Z$ when $\ell=4$.
\end{lemma}

\begin{theorem}\label{lem:spectral-involution}
Let $\Gamma=\operatorname{Cay}(G,S)$ be an oriented Cayley graph over a finite abelian group $G$. If $\Gamma$ admits PST from $0$ to $z$, where $\ord(z)=2$, then the positive square-free integer $\Delta$ in Lemma \ref{lem:spectral-periodicity} belongs to $\{1,2\}$.
\end{theorem}

\begin{proof}
By Corollary \ref{cor:pst-periodicity}, if $\Gamma$ admits PST, then $\Gamma$ is periodic. Lemma~\ref{lem:spectral-periodicity} gives
$$
\theta_\chi=\ii\sqrt \Delta\,\eta_\chi,\qquad \eta_\chi\in\Z\quad(\chi\in\Ghat),
$$
where $\Delta>0$ is square-free.

Note that $\ord(z)=2$. Then $2\mid n$. Write
$$
n=\mathrm{Exp}(G)=2^a q,
$$
where $a\geq1$ and $q$ is odd. Since $z\ne0$, there exists a character $\chi\in\Ghat$ such that $\chi(z)\ne1$. As
$$
\chi(z)^2=\chi(2z)=1,
$$
we have $\chi(z)=-1$.

Set $\psi=\chi^q$. Since $q$ is odd,
\begin{equation}\label{psiz}
 \psi(z)=(-1)^q=-1.
\end{equation}
Moreover, for every $x\in G$,
$$
\psi(x)^{2^a}=\chi(x)^{q2^a}=\chi(nx)=1.
$$
Thus all values of $\psi$ are $2^a$-th roots of unity, and by \eqref{eq:babai-skew-eigenvalues} we have
$$
\theta_\psi=\sum_{s\in S}\bigl(\psi(s)-\overline{\psi(s)}\bigr)\in\Q(\zeta_{2^a}).
$$
By \eqref{eq:phase} and \eqref{psiz}, we get
$$
e^{\tau\theta_\psi}=\overline{\psi(z)}=-1.
$$
Hence $\theta_\psi\ne0$, and therefore $\eta_\psi\ne0$. Consequently,
$$
\ii\sqrt \Delta=\frac{\theta_\psi}{\eta_\psi}\in\Q(\zeta_{2^a}),
$$
so
\begin{equation}\label{eq:involution-field}
\Q(\ii\sqrt \Delta)\subseteq\Q(\zeta_{2^a}).
\end{equation}

By \eqref{eq:involution-field} and \cite[Lemma~6.5]{GZ}, every odd prime divisor of $\Delta$ must divide $2^a$. Thus $\Delta$ has no odd prime divisor. Since $\Delta$ is positive and square-free, it follows that $\Delta\in\{1,2\}$.
\end{proof}

Combining Lemma \ref{lem:chan-transfer} and Theorem \ref{lem:spectral-involution}, we get the following result.

\begin{corollary}\label{lem:spectral}
Suppose that the oriented Cayley graph $\Gamma=\Cay(G,S)$ admits PST from $0$ to $z$. Let $\ell=\ord(z)$. Then
\begin{equation}\label{eq:types}
 (\Delta,\ell)\in\{(1,2),(1,4),(2,2),(3,3)\}.
\end{equation}
\end{corollary}

\section{Connection fibres and Sylow decomposition}\label{sec:counts}

\begin{lemma}[Chinese remainder theorem]\label{lem:crt}
Let $k$ and $l$ be coprime positive integers. For any integers $r$ and $s$, there is a unique residue class $u$ modulo $kl$ satisfying
$$
u\equiv r\pmod k,\qquad u\equiv s\pmod l.
$$
\end{lemma}

By Corollary~\ref{lem:spectral}, PST can occur only in the spectral classes $\Delta\in\{1,2,3\}$. For each such $\Delta$, let $c$ be the least positive integer for which the cyclotomic field $\mathbb Q(\zeta_c)$ contains the quadratic field $\mathbb Q(\ii\sqrt{\Delta})$, called \emph{quadratic conductor}. Let $p$ be the unique prime divisor of $c$. Thus
$$
(c,p)=
\begin{cases}
(4,2),&\text{if}~\Delta=1,\\
(8,2),&\text{if}~\Delta=2,\\
(3,3),&\text{if}~\Delta=3.
\end{cases}
$$
The corresponding parameters and scalar subgroups are listed in Table~\ref{eq:galois-table}.

\begin{table}[ht]
\centering
\begin{tabular}{c c c l c}
\hline
$\Delta$ & $p$ & $c$ & $H_\Delta(n)$ &  $\ell$\\
\hline
$1$ & $2$ & $4$ & $\{u\in\mathbb Z_n^{\times}:u\equiv1\pmod4\}$ & $2,4$\\
$2$ & $2$ & $8$ & $\{u\in\mathbb Z_n^{\times}:u\equiv1,3\pmod8\}$ & $2$\\
$3$ & $3$ & $3$ & $\{u\in\mathbb Z_n^{\times}:u\equiv1\pmod3\}$ & $3$\\
\hline
\end{tabular}
\caption{The three possible spectral cases.}\label{eq:galois-table}
\end{table}

If $c\mid n$, then by the definition of $H_\Delta(n)$ in Table \ref{eq:galois-table}, it is easy to verify that $H_\Delta(n)$ is a subgroup of $\Z_n^\times$. It acts on $G$  by scalar multiplication:
$$
u\cdot x=ux \qquad(u\in H_\Delta(n),\ x\in G).
$$
This operation is well defined since $n=\mathrm{Exp}(G)$. Moreover,
$$
1\cdot x=x,\qquad u\cdot(v\cdot x)=u(vx)=(uv)\cdot x,
$$
so it defines a group action. For $x\in G$, its orbit under $H_\Delta(n)$ is given by
$$
H_\Delta(n)x=\{ux:u\in H_\Delta(n)\}.
$$
Any two orbits are either equal or disjoint. Since every element belongs to its own orbit, the distinct orbits form a partition of $G$. The following proposition is a direct specialization of Godsil and Zhang \cite[Theorem~8.1]{GZ}. We express their orbit condition as scalar invariance for use in the fibre decomposition below. For clarity, we give a short proof.

\begin{proposition}\label{prop:galois}
For $\Delta\in\{1,2,3\}$, all the eigenvalues of the nonempty oriented Cayley graph $\operatorname{Cay}(G,S)$ belong to $\ii\sqrt{\Delta}\Z$ if and only if $c\mid n$ and
\begin{equation}\label{eq:invariance}
uS=S\quad(u\in H_\Delta(n)).
\end{equation}
\end{proposition}

\begin{proof}
Suppose first that all eigenvalues belong to $\ii\sqrt{\Delta}\mathbb Z$. Since $\operatorname{Cay}(G,S)$ is nonempty, there exists a nonzero eigenvalue $\theta_\chi=k\ii\sqrt{\Delta}$, where $k\in\mathbb Z\setminus\{0\}$.
Thus
$$
\ii\sqrt{\Delta} =\frac{\theta_\chi}{k}\in\mathbb Q(\zeta_n),
$$
and hence $\mathbb Q(\ii\sqrt{\Delta})\subseteq\mathbb Q(\zeta_n)$. Since $c$ is the quadratic conductor of $\mathbb Q(\ii\sqrt{\Delta})$, we obtain
$$
\mathbb Q(\ii\sqrt{\Delta})\subseteq \mathbb Q(\zeta_c)\cap\mathbb Q(\zeta_n)=\mathbb Q\bigl(\zeta_{\gcd(c,n)}\bigr).
$$
By the minimality of $c$, $c\le\gcd(c,n)\le c$, and therefore $c\mid n$.

Apply \cite[Theorem~8.1(ii)]{GZ} with connection sets $C_1=S$ and $C_2=-S$. It follows that all eigenvalues belong to $\ii\sqrt{\Delta}\Z$ if and only if $S$ is a union of $H_\Delta(n)$-orbits. We verify that this orbit condition is equivalent to \eqref{eq:invariance}. For $x\in G$, write
$$
H_\Delta (n)x=\{hx:h\in H_\Delta(n)\}.
$$
For every $u\in H_\Delta(n)$, we have
$$
u(H_\Delta (n)x)
=\{(uh)x:h\in H_\Delta(n)\}
=H_\Delta (n)x.
$$
Thus any union of these orbits is invariant under every $u\in H_\Delta(n)$, which gives \eqref{eq:invariance}.

Conversely, on the one hand, by \eqref{eq:invariance}, for $x\in S$ and $h\in H_\Delta(n)$, we have $hx\in hS=S$, so $H_\Delta (n)x\subseteq S$. Thus,  $\bigcup_{x\in S}H_\Delta (n)x \subseteq S$. On the other hand, $1\in H_\Delta(n)$ gives $x\in H_\Delta (n)x$. It follows that $S\subseteq \bigcup_{x\in S}H_\Delta (n)x$. Hence,
$$
S=\bigcup_{x\in S}H_\Delta(n) x.
$$

This proof is complete.
\end{proof}

For each $\Delta\in\{1,2,3\}$, let $p,c$ be the corresponding parameters in Table~\ref{eq:galois-table}. Write $G=P\oplus K$, where $P$ is the Sylow $p$-subgroup of $G$ and $p\nmid |K|$, and set
$$
a=\mathrm{Exp}(P),\qquad b=\mathrm{Exp}(K).
$$
We use this notation throughout. Furthermore, we identify $\widehat G$ with $\widehat P\times\widehat K$ via the character
$$
\chi:(x,y)\longmapsto\alpha(x)\beta(y).
$$
where $(\alpha, \beta)\in \widehat{P}\times\widehat{K}$. Let $\operatorname{Cay}(G,S)$ be a nonempty oriented Cayley graph over a finite abelian group $G$. Define
\begin{equation}\label{eq:fibres}
 S_y=\{x\in P:(x,y)\in S\}\quad(y\in K).
\end{equation}
Then the set $S$ can be written as $S=\bigcup_{y\in K}(S_y\times\{y\})$, and each $S_y$ is called the \emph{fibre of $S$ over $y$}. Especially, we call $S_0$ the \emph{central fibre}.

\begin{lemma}\label{lem:fibre-invariance}
Let $\Gamma=\operatorname{Cay}(G,S)$ be a nonempty oriented Cayley graph over a finite abelian group $G$. Fix $\Delta\in\{1,2,3\}$, with $p$ and $c$ as in Table \ref{eq:galois-table}. Then all eigenvalues of $\Gamma$ belong to $\ii\sqrt \Delta\,\mathbb Z$ if and only if $c\mid n=\mathrm{Exp}(G)$, and for every $y\in K$,
\begin{equation}\label{eq:fibre-properties}
\begin{aligned}
S_{vy}&=S_y
&&\text{for every }v\in\mathbb Z_b^\times,\\
uS_y&=S_y
&&\text{for every }u\in H_\Delta(a).
\end{aligned}
\end{equation}
\end{lemma}

\begin{proof}
Since $P$ is a $p$-group and $p\nmid |K|$, we have
\begin{equation}\label{ab1nab}
\gcd(a,b)=1,\qquad n=ab ,\qquad p\nmid b.
\end{equation}
If all eigenvalues of $\Gamma$ belong to $\ii\sqrt \Delta\,\mathbb Z$, then by Proposition \ref{prop:galois}, we get $c\mid n$. Note that $c$ is a power of $p$ in Table \ref{eq:galois-table}. It follows from \eqref{ab1nab} that $c\mid a$.

First, let $v\in\mathbb Z_b^\times$. By Lemma \ref{lem:crt}, there exists an integer $t$ such that
\begin{equation}\label{tab1}
t\equiv1\pmod a,\qquad t\equiv v\pmod b.
\end{equation}
It follows that
$$
\gcd(t,a)=\gcd(t,b)=1,
$$
and hence $t\in\mathbb Z_n^\times$. Since $c\mid a$, we also have $t\equiv1\pmod c$. By the definition of $H_\Delta(n)$ in Table \ref{eq:galois-table}, we have $t\in H_\Delta(n)$. Thus, $tS=S$. By \eqref{tab1}, for every $x\in P$ and $y\in K$, we have
$$
\begin{aligned}
x\in S_y
&\Longleftrightarrow (x,y)\in S\\
&\Longleftrightarrow t(x,y)\in S\\
&\Longleftrightarrow (x,vy)\in S\\
&\Longleftrightarrow x\in S_{vy}.
\end{aligned}
$$
Thus $S_{vy}=S_y$.

Next, let $u\in H_\Delta(a)$. Again by Lemma \ref{lem:crt}, choose an integer $t^{\prime}$ such that
\begin{equation}\label{tabu}
t^{\prime}\equiv u\pmod a,\qquad t^{\prime}\equiv1\pmod b.
\end{equation}
Since $u\in\mathbb Z_a^\times$, \eqref{tabu} implies $t^{\prime}\in\mathbb Z_n^\times$. Furthermore, $c\mid a$ gives $t^{\prime}\equiv u\pmod c$. Hence $u\in H_\Delta(a)$ implies $t^{\prime}\in H_\Delta(n)$, and therefore $t^{\prime}S=S$. It follows that for every $x\in P$ and $y\in K$,
$$
\begin{aligned}
x\in S_y
&\Longleftrightarrow (x,y)\in S\\
&\Longleftrightarrow t^{\prime}(x,y)\in S\\
&\Longleftrightarrow (ux,y)\in S\\
&\Longleftrightarrow ux\in S_y.
\end{aligned}
$$
Then we conclude that $uS_y=S_y$. This proves \eqref{eq:fibre-properties}.

Conversely, since $c$ is a power of $p$ in Table \ref{eq:galois-table} and $p\nmid b$, $c\mid n=ab$ implies that  $c\mid a$. Let $t\in H_\Delta(n)$, and let
$$
u \equiv t \pmod a,\qquad v\equiv t \pmod b.
$$
Since $t\in\mathbb Z_n^\times$, we have
$$
u\in\mathbb Z_a^\times,\qquad
v\in\mathbb Z_b^\times.
$$
Moreover, $c\mid a$ and $u\equiv t\pmod a$ imply $u\equiv t\pmod c$. Hence, $t\in H_\Delta(n)$ gives $u\in H_\Delta(a)$. By \eqref{eq:fibre-properties},
$$
uS_y=S_y=S_{vy}
\qquad\text{for every }y\in K.
$$

Since
$$
S=\bigcup_{y\in K}\bigl(S_y\times\{y\}\bigr)
$$
and $t(x,y)=(ux,vy)$, we obtain
$$
\begin{aligned}
tS
&=\bigcup_{y\in K}\bigl(uS_y\times\{vy\}\bigr)\\
&=\bigcup_{y\in K}\bigl(S_{vy}\times\{vy\}\bigr)\\
&=S.
\end{aligned}
$$
Therefore $tS=S$ for every $t\in H_\Delta(n)$. Together with $c\mid n$, Proposition \ref{prop:galois} now implies that all eigenvalues of $\Gamma$ belong to $\ii\sqrt \Delta\,\mathbb Z$.
\end{proof}

The following lemma records the resulting character-sum calculation in a form suited to the decomposition $G=P\oplus K$. For each $\alpha\in\widehat P$ and $y\in K$, set
\begin{equation}\label{nkconut}
n_{\alpha,k}(y)
=
|\{x\in S_y:\alpha(x)=\zeta_c^k\}|.
\end{equation}
Define
\begin{equation}\label{eq:counts}
b_\alpha(y)=
\begin{cases}
2\bigl(n_{\alpha,1}(y)-n_{\alpha,3}(y)\bigr),
& \Delta=1,\\[2mm]
n_{\alpha,1}(y)+n_{\alpha,3}(y)
-n_{\alpha,5}(y)-n_{\alpha,7}(y),
& \Delta=2,\\[2mm]
n_{\alpha,1}(y)-n_{\alpha,2}(y),
& \Delta=3.
\end{cases}
\end{equation}

\begin{lemma}\label{lem:counts}
Let $\operatorname{Cay}(G,S)$ be a nonempty oriented Cayley graph over a finite abelian group $G$. Suppose that all eigenvalues of $\operatorname{Cay}(G,S)$ belong to $\ii\sqrt \Delta\,\mathbb Z$ for some $\Delta\in\{1,2,3\}$. Then the eigenvalue of $\operatorname{Cay}(P,S_y)$ corresponding to $\alpha\in\widehat P$ is
$$
\lambda_\alpha(y)=\ii\sqrt \Delta \,b_\alpha(y).
$$
Moreover, for the character $\chi:(x,y)\mapsto\alpha(x)\beta(y)$, where $\alpha\in\widehat P$ and $\beta\in\widehat K$, the corresponding eigenvalue of $\operatorname{Cay}(G,S)$ is $\ii\sqrt \Delta\,\eta_{\alpha,\beta}$, where
\begin{equation}\label{eq:fibre-transform}
\eta_{\alpha,\beta}
=\sum_{y\in K}b_\alpha(y)\beta(y)\in\mathbb Z.
\end{equation}
\end{lemma}

\begin{proof}
By Proposition~\ref{prop:galois} and Lemma~\ref{lem:fibre-invariance}, we have $c\mid n$, and the fibres satisfy \eqref{eq:fibre-properties}. Taking $v=-1$ in \eqref{eq:fibre-properties}, we obtain $S_{-y}=S_y$ for every $y\in K$. Since $S\cap(-S)=\emptyset$, it follows that
$$
S_y\cap(-S_y)=S_y\cap(-S_{-y})=\emptyset.
$$
Thus $\operatorname{Cay}(P,S_y)$ is an oriented Cayley graph.

Fix $\alpha\in\widehat P$ and $y\in K$. By \eqref{eq:babai-skew-eigenvalues}, we get
\begin{equation}\label{eq:fibre-character-sum}
\lambda_\alpha(y)
=\sum_{x\in S_y}
\bigl(\alpha(x)-\overline{\alpha(x)}\bigr).
\end{equation}
Note that $\alpha(ux)=\alpha(x)^u$. Then by \eqref{eq:fibre-properties}, for every $u\in H_\Delta(a)$ and $\omega^a=1$, we have
\begin{equation}\label{eq:root-multiplicities}
|\{x\in S_y:\alpha(x)=\omega^u\}|=|\{x\in S_y:\alpha(x)=\omega\}|.
\end{equation}

Since $c$ is a power of $p$ in Table \ref{eq:galois-table} and $p\nmid b$, we have $\gcd(c,b)=1$. Thus $c\mid n=ab$ implies $c\mid a$. Set $l=a/c$. Since $P$ is a Sylow $p$-subgroup of $G$, both $a$ and $c$ are powers of $p$. Then for every $0\le j<l$ we have
$$
\gcd(1+cj,a)=1,\qquad 1+cj\equiv1\pmod c.
$$
Hence $1+cj\in H_\Delta(a)$, and by \eqref{eq:fibre-properties}, we obtain
\begin{equation}\label{eq:sum1}
\begin{aligned}
\sum_{x\in S_y}\alpha(x)
&=\frac1l\sum_{j=0}^{l-1}\sum_{x\in S_y}\alpha((1+cj)x)\\
&=\sum_{x\in S_y}\left(\alpha(x)\left(\frac1l\sum_{j=0}^{l-1}\alpha(x)^{cj}\right)\right).
\end{aligned}
\end{equation}

Since
$$
\bigl(\alpha(x)^c\bigr)^l=\alpha(x)^a=1,
$$
we have
\begin{equation}\label{eq:sum2}
\frac1l\sum_{j=0}^{l-1}\alpha(x)^{cj}=
\begin{cases}
1,&\alpha(x)^c=1,\\
0,&\alpha(x)^c\ne1.
\end{cases}
\end{equation}
Hence, by \eqref{eq:sum1} and \eqref{eq:sum2}, we get
$$
\sum_{x\in S_y}\alpha(x)=\sum_{\substack{x\in S_y\\\alpha(x)^c=1}}\alpha(x).
$$
It follows from \eqref{eq:fibre-character-sum} that
\begin{equation}\label{eq:low-order-character-sum}
\lambda_\alpha(y)
=\sum_{\substack{x\in S_y\\\alpha(x)^c=1}}\left(\alpha(x)-\overline{\alpha(x)}\right)=\sum_{k=1}^{c}n_{\alpha,k}(y)\bigl(\zeta_c^k-\zeta_c^{-k}\bigr).
\end{equation}

If $\Delta=1$, then $c=4$, and \eqref{eq:low-order-character-sum} gives
$$
\lambda_\alpha(y)=2i\bigl(n_{\alpha,1}(y)-n_{\alpha,3}(y)\bigr)=i\,b_\alpha(y).
$$

If $\Delta=2$, then $c=8$. Since $3\in H_2(a)$, \eqref{eq:root-multiplicities} gives
$$
n_{\alpha,2}(y)=n_{\alpha,6}(y).
$$
Hence
$$
n_{\alpha,2}(y)\bigl(\zeta_8^2-\zeta_8^{-2}\bigr)+n_{\alpha,6}(y)\bigl(\zeta_8^6-\zeta_8^{-6}\bigr)=0.
$$
Combining this with \eqref{eq:low-order-character-sum}, we get
$$
\begin{aligned}
\lambda_\alpha(y)
&=i\sqrt2\bigl(n_{\alpha,1}(y)+n_{\alpha,3}(y)-n_{\alpha,5}(y)-n_{\alpha,7}(y)\bigr)\\
&=i\sqrt2\,b_\alpha(y).
\end{aligned}
$$

If $\Delta=3$, then $c=3$. By \eqref{eq:low-order-character-sum}, we have
$$
\lambda_\alpha(y)=i\sqrt3\bigl(n_{\alpha,1}(y)-n_{\alpha,2}(y)\bigr)
=i\sqrt3\,b_\alpha(y).
$$

Now let $\beta\in\widehat K$. By \eqref{eq:babai-skew-eigenvalues}, the corresponding eigenvalue of $\operatorname{Cay}(G,S)$ is
$$
\begin{aligned}
\theta_{\alpha,\beta}
&=\sum_{y\in K}\sum_{x\in S_y} \bigl(\alpha(x)\beta(y)-\overline{\alpha(x)}\,\overline{\beta(y)}\bigr)\\
&=\sum_{y\in K}\sum_{x\in S_y}\alpha(x)\beta(y)-\sum_{y\in K}\sum_{x\in S_y}\overline{\alpha(x)}\,\overline{\beta(y)}\\
&=\sum_{y\in K}\sum_{x\in S_y}\alpha(x)\beta(y)-\sum_{y\in K}\sum_{x\in S_{-y}}\overline{\alpha(x)}\,\overline{\beta(-y)}\\
&=\sum_{y\in K}\sum_{x\in S_y}\alpha(x)\beta(y)-\sum_{y\in K}\sum_{x\in S_{y}}\overline{\alpha(x)}\beta(y)\\
&=\sum_{y\in K}\beta(y)\left(\sum_{x\in S_y}\alpha(x)-\sum_{x\in S_{y}}\overline{\alpha(x)}\right)\\
&=\sum_{y\in K}\beta(y)\lambda_\alpha(y)\\
&=\ii\sqrt \Delta \sum_{y\in K}b_\alpha(y)\beta(y).
\end{aligned}
$$
By hypothesis, $\theta_{\alpha,\beta}\in \ii\sqrt{\Delta}\,\mathbb Z$. Therefore
$$
\eta_{\alpha,\beta}=\frac{\theta_{\alpha,\beta}}{\ii\sqrt{\Delta}}=\sum_{y\in K}b_\alpha(y)\beta(y)\in\mathbb Z.
$$
\end{proof}

\begin{lemma}\label{lem:divisibility}
Keep the notation and assumption of Lemma~\ref{lem:counts}. Then for every $\alpha\in\widehat P$ and every integer $r\ge0$, we have
$$
p^r\mid \eta_{\alpha,\beta}
\quad\text{for all }\beta\in\widehat K
\quad\Longleftrightarrow\quad
p^r\mid b_\alpha(y)
\quad\text{for all }y\in K.
$$
\end{lemma}

\begin{proof}
Fix $\alpha\in\widehat P$ and an integer $r\ge0$. Suppose first that $p^r\mid \eta_{\alpha,\beta}$ for every $\beta\in\widehat K$. By Fourier inversion in \eqref{eq:fibre-transform}, we have
$$
\frac{|K|b_\alpha(y)}{p^r}=\sum_{\beta\in\widehat K} \frac{\eta_{\alpha,\beta}}{p^r}\overline{\beta(y)}.
$$
It is easy to see that the right side is an integer linear combination of roots of unity, and hence an algebraic integer. Since the left side is rational, it must be an integer. Thus $p^r\mid |K|b_\alpha(y)$. As $p\nmid |K|$, we obtain $p^r\mid b_\alpha(y)$ for every $y\in K$.

Conversely, suppose that $p^r\mid b_\alpha(y)$ for every $y\in K$.
Then
$$
\frac{\eta_{\alpha,\beta}}{p^r}=\sum_{y\in K}\frac{b_\alpha(y)}{p^r}\beta(y)
$$
is an algebraic integer. It is also rational because $\eta_{\alpha,\beta}\in\mathbb Z$. Hence $\eta_{\alpha,\beta}/p^r\in\mathbb Z$, as required.
\end{proof}

\section{Perfect state transfer on oriented Cayley graphs over finite abelian group}\label{sec:criterion}
For a nonzero integer $k$, define
$$
\nu_p(|k|)=\max\{r\in\Z_{\ge0}:p^r\mid k\}.
$$
Let $\Gamma=\operatorname{Cay}(G,S)$ be a nonempty oriented Cayley graph over a finite abelian group $G$, with $n=\mathrm{Exp}(G)$. Suppose that $c\mid n$ and that the connection set $S$ satisfies \eqref{eq:invariance}. Set
\begin{equation}\label{eq:valuation}
\kappa=\min_{b_\alpha(y)\ne0}\nu_p(|b_\alpha(y)|).
\end{equation}
By Lemma~\ref{lem:divisibility} and \eqref{gnchi}, we have $\kappa=\nu_p(g)$.

\begin{theorem}\label{thm:fibres}
Let $\Gamma=\operatorname{Cay}(G,S)$ be a nonempty oriented Cayley graph over a finite abelian group $G$. Then $\Gamma$ admits PST if and only if there is a row of Table~\ref{eq:galois-table} such that $c\mid\mathrm{Exp}(G)$, \eqref{eq:fibre-properties} holds for the corresponding decomposition $G=P\oplus K$, and the following two conditions hold for some order $\ell$ in the last column of that row:
\begin{enumerate}
\item[\rm (i)] 
\begin{equation}\label{eq:noncentral}
b_\alpha(y)\equiv0\pmod{\ell p^\kappa} \qquad (\alpha\in\widehat P,\ y\in K\setminus\{0\}).
\end{equation}
\item[\rm (ii)]  There is an element $w\in P$ of order $\ell$ such that
\begin{equation}\label{eq:central}
\alpha(w)=\zeta_\ell^{\,b_\alpha(0)/p^\kappa} \qquad(\alpha\in\widehat P).
\end{equation}
\end{enumerate}
Here $b_\alpha(y)$ and $\kappa$ are defined in \eqref{eq:counts} and \eqref{eq:valuation}, respectively.
\end{theorem}

\begin{proof}
Suppose first that $\Gamma$ admits PST from $0$ to a vertex of order $\ell$. By Corollary~\ref{lem:spectral}, we know that all eigenvalues belong to $\ii\sqrt{\Delta}\mathbb Z$. Then it follows from Lemma~\ref{lem:fibre-invariance} that $c\mid \mathrm{Exp}(G)$ and $S$ satisfies \eqref{eq:fibre-properties}. By Lemma~\ref{lem:counts}, the eigenvalues of $\Gamma$ are given by $\ii\sqrt{\Delta}\,\eta_{\alpha,\beta}$. Write $g=p^\kappa g_0$. Since $\kappa=\nu_p(g)$ and $\ell$ is a power of $p$, we have $\gcd(g_0,\ell)=1$.

By Theorem~\ref{thm:times}, there exists an element $z_0\in G$ of the same order $\ell$ satisfying \eqref{eq:normalized}.  Write $z_0=(w_0,v)$ with $w_0\in P$ and $v\in K$. Since $\ell z_0=0$, we have $\ell v=0$, so $\ord(v)$ divides both $\ell$ and $|K|$. As $\ell$ is a power of $p$ and $p\nmid|K|$, we have $\gcd(\ell,|K|)=1$. Thus $v=0$, and hence $z_0=(w_0,0)$. Thus for each $\chi:(x,y)\mapsto\alpha(x)\beta(y)\in  \widehat G$, where $\alpha\in\widehat P$ and $\beta\in\widehat K$, by Theorem~\ref{thm:times} we have
$$
\chi(z_0)=\zeta_\ell^{\,\eta_{\alpha,\beta}/g}=\alpha(w_0)\beta(0)=\alpha(w_0).
$$
Set $z=g_0z_0=(w,0)$. Since $\gcd(g_0,\ell)=1$, we have $\ord (w)=\ell$ and
\begin{equation}\label{chialpha}
\chi(z)=\alpha(w_0)^{g_0}=\zeta_\ell^{\,g_0\eta_{\alpha,\beta}/g}=\zeta_\ell^{\,\eta_{\alpha,\beta}/p^\kappa}.
\end{equation}

Let $1\in\widehat K$ denote the trivial character. Fix $\alpha\in\widehat P$. By \eqref{chialpha}, for any $\beta\in\widehat K$, we obtain
\begin{equation}\label{etamod}
\eta_{\alpha,\beta}\equiv\eta_{\alpha,1} \pmod{\ell p^\kappa}.
\end{equation}
For $y\ne0$, by Fourier inversion in \eqref{eq:fibre-transform} and character orthogonality, we get
\begin{equation}\label{FOURIER}
\begin{aligned}
\frac{|K|b_\alpha(y)}{\ell p^\kappa}
&=
\sum_{\beta\in\widehat K}
\frac{\eta_{\alpha,\beta}}{\ell p^\kappa}
\overline{\beta(y)}\\
&=
\sum_{\beta\in\widehat K}
\frac{\eta_{\alpha,\beta}-\eta_{\alpha,1}}{\ell p^\kappa}
\overline{\beta(y)}
\qquad
\left(\text{since}~~
\sum_{\beta\in\widehat K}\overline{\beta(y)}=0
\right).
\end{aligned}
\end{equation}
From \eqref{etamod}, the right side of \eqref{FOURIER} is an integer linear combination of roots of unity, and hence an algebraic integer. Since the left side of \eqref{FOURIER} is rational, it is an integer. Hence, we have $\ell p^\kappa\mid |K|b_\alpha(y)$. Since $\gcd(\ell p^\kappa,|K|)=1$, this proves \eqref{eq:noncentral}.

Taking the trivial character in \eqref{eq:fibre-transform} and by \eqref{eq:noncentral}, we obtain
$$
\eta_{\alpha,1}=\sum_{y\in K}b_\alpha(y)\equiv b_\alpha(0)\pmod{\ell p^\kappa}.
$$
Then by \eqref{chialpha}, we have
$$
\alpha(w)=\zeta_\ell ^{\,\eta_{\alpha,1}/p^\kappa}=\zeta_\ell ^{\,b_\alpha(0)/p^\kappa},
$$
which proves \eqref{eq:central}.

Conversely , suppose that a row of Table~\ref{eq:galois-table} satisfies $c\mid \mathrm{Exp}(G)$ and $S$ satisfies \eqref{eq:fibre-properties}, then all eigenvalues belong to $\ii\sqrt{\Delta}\mathbb Z$. And by \eqref{eq:noncentral} and \eqref{eq:central}, there exists an element $w\in P$ of order $\ell $. By Lemma~\ref{lem:counts}, \eqref{eq:fibre-transform} holds with $\eta_{\alpha,\beta}\in\mathbb Z$. Again write $g=p^\kappa g_0$. Since $\kappa=\nu_p(g)$ and $\ell $ is a power of $p$, we have $\gcd(g_0,\ell )=1$.

By \eqref{eq:fibre-transform} and \eqref{eq:noncentral}, for $\alpha\in\widehat P$, $\beta\in\widehat K$, we know that
$$
\frac{\eta_{\alpha,\beta}-b_\alpha(0)}{\ell p^\kappa} = \sum_{y\in K\setminus\{0\}} \frac{b_\alpha(y)}{\ell p^\kappa}\beta(y)
$$
is an algebraic integer. It is also rational, so it is an integer. Therefore
\begin{equation}\label{eq:global-fibre-congruence}
\eta_{\alpha,\beta}\equiv b_\alpha(0)\pmod{\ell p^\kappa}.
\end{equation}
Together with \eqref{eq:central}, this gives
$$
\zeta_\ell ^{\,\eta_{\alpha,\beta}/p^\kappa}=\zeta_\ell ^{\,b_\alpha(0)/p^\kappa}=\alpha(w).
$$
Since $\gcd(g_0,\ell )=1$, there exists an integer $r$ such that $rg_0\equiv1\pmod \ell $. Note that $g=p^\kappa g_0$ and $\eta_{\alpha,\beta}/g\in\mathbb Z$. It follows that
$$
\begin{aligned}
\alpha(rw)=\zeta_\ell ^{\,r\eta_{\alpha,\beta}/p^\kappa}=\zeta_\ell ^{\,rg_0\eta_{\alpha,\beta}/g}=\zeta_\ell ^{\,\eta_{\alpha,\beta}/g}.
\end{aligned}
$$
Moreover, we have $\gcd(r,\ell )=1$ since $rg_0\equiv1\pmod \ell $. Hence, $(rw,0)$ has order $\ell $ and satisfies \eqref{eq:normalized}. We conclude from Theorem~\ref{thm:times} that $\Gamma$ admits PST from $(0,0)$ to $(-rw,0)$.
\end{proof}

The following corollary follows directly from the proof of Theorem~\ref{thm:fibres}.

\begin{corollary}\label{cor:fibre-transfer}
Suppose that the conditions of Theorem~\ref{thm:fibres} hold for a row of Table~\ref{eq:galois-table}, and an element $w\in P$ of order $\ell $. Write $g=p^\kappa g_0$, and choose an integer $r$ such that $rg_0\equiv1\pmod \ell $. Then $\Gamma$ admits PST from $0$ to $z=(-rw,0)$ at time
$$
\tau=\frac{2\pi}{\ell g\sqrt{\Delta}}.
$$
\end{corollary}
Moreover, if $\Gamma$ admits PST from $0$ to $z$ at time $\tau$, then by Proposition \ref{prop:phase}, we have
$$
U(j\tau)=T_{jz} \qquad(j\in\mathbb Z_{\ge0}),
$$
and the vertices reached from $0$ at these times form the cyclic subgroup
$$
\{jz:0\le j<\ell \}=\{(-jrw,0):0\le j<\ell \}=\langle(w,0)\rangle,
$$
which has order $\ell $. If $\ell $ is the largest allowed order satisfying the conditions of Theorem~\ref{thm:fibres}, then we call $\langle z\rangle$ \emph{the full transfer subgroup} of $\Gamma$.

\begin{corollary}\label{cor:core}
Let $\Gamma=\operatorname{Cay}(G,S)$ be a nonempty oriented Cayley graph over a finite abelian group $G$. If $\Gamma$ admits PST, then $S_0\ne\emptyset$ and $\Cay(P,S_0)$ admits PST.
\end{corollary}

\begin{proof}
Since $\Gamma$ admits PST, fix a row of Table~\ref{eq:galois-table} satisfying the conditions of Theorem~\ref{thm:fibres}, and use the corresponding notation. Then there is an element $w\in P$ of order $\ell $ satisfying
\eqref{eq:noncentral} and \eqref{eq:central}.

We first show that $S_0\ne\emptyset$. By the definition of $\kappa$, for any $\alpha\in\widehat P$, $ y\in K$, we have
$$
p^\kappa\mid b_\alpha(y).
$$
Since $\ell >1$ is a power of $p$ in Table~\ref{eq:galois-table}, \eqref{eq:noncentral} implies that for any $\alpha\in\widehat P$ and $ y\ne0$,
$$
p^{\kappa+1}\mid b_\alpha(y).
$$
Hence, there exists $\alpha_0\in\widehat P$ such that
$$
\nu_p\bigl(|b_{\alpha_0}(0)|\bigr)=\kappa.
$$
In particular, $b_{\alpha_0}(0)\ne0$. If $S_0=\emptyset$, then by \eqref{nkconut} and \eqref{eq:counts}, we have $b_\alpha(0)=0$ for every $\alpha$, a contradiction to $b_{\alpha_0}(0)\ne0$. Hence $S_0\ne\emptyset$.

By Lemma~\ref{lem:counts}, the eigenvalues of $\operatorname{Cay}(P,S_0)$ are $\ii\sqrt{\Delta}\,b_\alpha(0)$. Let
$$
g_{\mathrm{cen}}=\gcd\{|b_\alpha(0)|:\alpha\in\widehat P\}.
$$
Note that $p^\kappa\mid b_\alpha(0)$ for each $\alpha\in\widehat P$, while $p^{\kappa+1}\nmid b_{\alpha_0}(0)$. Thus
$$
\nu_p(g_{\mathrm{cen}})=\kappa.
$$
 Since $P$ is a $p$-group, by Lemma~\ref{lem:g-divides}, we know that $g_{\mathrm{cen}}$ is a power of $p$. Hence we let
$$
g_{\mathrm{cen}}=p^\kappa.
$$
Set
$$
\tau=\frac{2\pi}{\ell p^\kappa\sqrt{\Delta}}.
$$
For every $\alpha\in\widehat P$, by Lemma~\ref{lem:counts} and \eqref{eq:central}, we get
$$
\begin{aligned}
e^{\tau\lambda_\alpha(0)}=\exp\left(\frac{2\pi i\,b_\alpha(0)}{\ell p^\kappa}\right)=\zeta_\ell ^{\,b_\alpha(0)/p^\kappa}=\overline{\alpha(-w)}.
\end{aligned}
$$
By Theorem \ref{thm:times}, we conclude that $\operatorname{Cay}(P,S_0)$ admits PST from $0$ to $-w$ at time $\tau$.
\end{proof}

Finally, Example~\ref{ex:loss-four} gives a $\operatorname{Cay}(P,S_0)$ whose full transfer subgroup has order four, whereas that of $\Gamma=\operatorname{Cay}(G,S)$ has order two. Hence, the orders of their full transfer subgroups need not coincide.

\begin{example}\label{ex:loss-four}
Take $G=\Z_8\oplus\Z_3$ and define
$$
S=\bigcup_{y\in\Z_3}(S_y\times\{y\}), \qquad S_0=\{1,2,5\},\qquad S_1=S_2=\{1,5\}.
$$
Clearly, $S\cap(-S)=\emptyset$. By \eqref{eq:babai-skew-eigenvalues}, we have
\begin{equation}\label{SpectralEXP}
\begin{aligned}
\operatorname{Spec}\bigl(\operatorname{Cay}(G,S)\bigr)
&=
\left\{
0^{[10]},\,
(2\ii)^{[6]},\,
(-2\ii)^{[6]},\,
12\ii,\,-12\ii
\right\},\\
\operatorname{Spec}\bigl(\operatorname{Cay}(\mathbb Z_8,S_0)\bigr)
&=
\left\{
0^{[2]},\,
(2\ii)^{[2]},\,
(-2\ii)^{[2]},\,
4\ii,\,-4\ii
\right\}.
\end{aligned}
\end{equation}
Thus all eigenvalues of $\operatorname{Cay}(G,S)$ and $\operatorname{Cay}(\mathbb Z_8,S_0)$ lie in $\ii\mathbb Z$, and we take $\Delta=1$, $p=2$, and $c=4$ in Table \ref{eq:galois-table}. Moreover, \eqref{SpectralEXP} gives
\begin{equation}\label{EXPv2g}
g=g_{\mathrm{cen}}=2,
\qquad
\nu_2(g)=\nu_2(g_\mathrm{cen})=1.
\end{equation}
For each $\alpha_j \in \widehat {\mathbb Z_8}$ and $x\in \mathbb Z_8$, we have $\alpha_j(x)=\zeta_8^{jx}$, $0\le j\le7$, the coefficients defined in \eqref{eq:counts} are listed in Table~\ref{table2}.
\begin{table}[H]
\centering
\begin{tabular}{c*{8}{c}}
\hline
$j$ & $0$ & $1$ & $2$ & $3$ & $4$ & $5$ & $6$ & $7$\\
\hline
$b_{\alpha_j}(0)$
& $0$ & $2$ & $4$ & $-2$ & $0$ & $2$ & $-4$ & $-2$\\
$b_{\alpha_j}(1)=b_{\alpha_j}(2)$
& $0$ & $0$ & $4$ & $0$ & $0$ & $0$ & $-4$ & $0$\\
\hline
\end{tabular}\caption{Values of $b_{\alpha_j}(y)$.}\label{table2}
\end{table}

First consider $\operatorname{Cay}(\Z_8,S_0)$. By Table~\ref{table2}, we have
$$
\frac{b_{\alpha_j}(0)}{p^{\nu_2(g_\mathrm{cen})}} =\frac{b_{\alpha_j}(0)}2\equiv j\pmod4.
$$
Taking $\ell =4$ and $w=2\in \Z_8$ in \eqref{eq:central}, we get
$$
\alpha_j(2)=\zeta_4^j =\zeta_4^{\,b_{\alpha_j}(0)/2}.
$$
By Theorem \ref{thm:fibres} and Corollary~\ref{cor:fibre-transfer}, we take $r=1$, then $\operatorname{Cay}(\Z_8,S_0)$ admits PST from $0$ to $6$. Then the full transfer subgroup is the cyclic subgroup of $\Z_8$ generated by $6$
$$
\langle6\rangle=\{0,2,4,6\}.
$$

Now consider $\operatorname{Cay}(G,S)$.

If $\ell =4$, then by \eqref{eq:noncentral} and \eqref{EXPv2g}, we get $\ell p^{\nu_2(g)}=8\mid b_{\alpha_j}(y)$ for every $j$ and $y\ne0$, a contradiction to
$$
b_{\alpha_2}(1)=b_{\alpha_2}(2)=4.
$$

If $\ell =2$, then from Table \ref{table2}, we have
$$
b_{\alpha_j}(y)\equiv0\pmod4  \qquad(y=1,2),
$$
and
$$
\alpha_j(4)=\zeta_2^j=\zeta_2^{b_{\alpha_j}(0)/2}.
$$
Thus \eqref{eq:noncentral} and \eqref{eq:central} hold with $\ell =2$ and $w=4$. By Theorem \ref{thm:fibres} and Corollary~\ref{cor:fibre-transfer}, taking $r=1$, we conclude that $\operatorname{Cay}(G,S)$ admits PST from $(0,0)$ to $(4,0)$ with the full transfer subgroup $\{(0,0),(4,0)\}$.
\end{example}

\section{A fibre-sum criterion for perfect state transfer}\label{fibre-sum}
Let $\Gamma=\operatorname{Cay}(G,S)$ be an oriented Cayley graph over a finite abelian group $G$. If $\Gamma=\operatorname{Cay}(G,S)$ admits PST, then all the eigenvalues of $\Gamma$ belong to $\ii\sqrt{\Delta}\Z$, where $\Delta\in\{1,2,3\}$. Fix the corresponding row of Table~\ref{eq:galois-table} and retain the associated Sylow decomposition $G=P\oplus K$. It follows from Lemma~\ref{lem:fibre-invariance} that each fibre $S_y$ is a union of $H_\Delta(a)$-orbits in $P$. For brevity, we write
\begin{equation}\label{OX1}
O_\Delta(x)=H_\Delta(a)x=\{ux:u\in H_\Delta(a)\} \qquad(x\in P).
\end{equation}

\begin{theorem} \label{thm:fibre-selection}
Let $\Gamma=\operatorname{Cay}(G,S)$ be a nonempty oriented Cayley graph over a finite abelian group $G$. Suppose that all the eigenvalues of $\Gamma$ belong to $\ii\sqrt{\Delta}\Z$ for some $\Delta\in\{1,2,3\}$. Then every fibre $S_y$ is a union of scalar orbits consisting of elements whose orders are divisible by $c$. More precisely, for every $z\in P$ of order $q$ with $c\mid q$, we have
\begin{equation}\label{SyOX}
S_y\cap\{uz:u\in\mathbb Z_q^\times\} \in \bigl\{ \emptyset,\, O_\Delta(z),\, -O_\Delta(z) \bigr\} \qquad(y\in K).
\end{equation}
Thus each fibre contains either neither of these two orbits or exactly one of them.
\end{theorem}

\begin{proof}
If all the eigenvalues of $\Gamma$ belong to $\ii\sqrt{\Delta}\Z$, then by Lemma~\ref{lem:fibre-invariance}, we have $c\mid n$ and \eqref{eq:fibre-properties}. Since $n=ab$ and $c$ is a power of $p$ with $p\nmid b$, we obtain $c\mid a$. Taking $v=-1$ in \eqref{eq:fibre-properties} gives $S_{-y}=S_y$. Together with $S\cap(-S)=\emptyset$, we have
$$
S_y\cap(-S_y)=S_y\cap(-S_{-y})=\emptyset.
$$

We first show that $c\mid\operatorname{ord}(z)$ for every $z\in S_y$. Suppose that $z\in S_y$ and $c\nmid\operatorname{ord}(z)$. Since $P$ is a $p$-group, the order of $z$ is a power of $p$.

If $\Delta=1$, then $p=2$ and $c=4$. Thus $4\nmid\operatorname{ord}(z)$ implies $\operatorname{ord}(z)\mid2$, so $2z=0$ and hence $z=-z\in S_y$, contradicting $S_y\cap(-S_y)=\emptyset$.

If $\Delta=2$, then $p=2$ and $c=8$. Thus $8\nmid\operatorname{ord}(z)$ implies $\operatorname{ord}(z)\mid4$, so $4z=0$ and hence $3z=-z$. Since $3\in H_\Delta(a)$, \eqref{eq:fibre-properties} gives $3S_y=S_y$. Consequently, $-z=3z\in S_y$, again contradicting $S_y\cap(-S_y)=\emptyset$.

If $\Delta=3$, then $p=3$ and $c=3$. Thus $3\nmid\operatorname{ord}(z)$ forces $\operatorname{ord}(z)=1$, so $z=0=-z$, which yields the same contradiction.

Therefore $c\mid\operatorname{ord}(z)$ for every $z\in S_y$.

Now let $z\in P$ have order $q$ with $c\mid q$. Reduction modulo $q$ maps $H_\Delta(a)$ onto $H_\Delta(q)$: since $c\mid q\mid a$ are powers of $p$, any integer representing an element of $H_\Delta(q)$ is also a unit modulo $a$ satisfying the same defining congruence modulo $c$. Hence
\begin{equation}\label{OH}
O_\Delta(z)=H_\Delta(a)z=\{uz:u\in H_\Delta(q)\}.
\end{equation}
Since $q$ is a power of $p$, by Table \ref{eq:galois-table}, we get
\begin{equation}\label{ZH}
\mathbb Z_q^\times =H_\Delta(q)\cup\bigl(-H_\Delta(q)\bigr).
\end{equation}
Note that $\ord(z)=q$. Together with \eqref{OH} and \eqref{ZH}, we obtain
$$
\{uz:u\in\mathbb Z_q^\times\}=O_\Delta(z)\cup\bigl(-O_\Delta(z)\bigr).
$$

Suppose that $S_y\cap O_\Delta(z)\ne\emptyset$. Then $hz\in S_y$ for some $h\in H_\Delta(a)$. Since $H_\Delta(a)$ is a group whenever $c\mid n$, we have $h^{-1}\in H_\Delta(a)$. By \eqref{eq:fibre-properties} we get
$$
z=h^{-1}(hz)\in h^{-1}S_y=S_y.
$$
Consequently, for every $u\in H_\Delta(a)$,
$$
uz\in uS_y=S_y,
$$
and hence $O_\Delta(z)\subseteq S_y$. Thus $S_y$ contains either all or none of $O_\Delta(z)$.

Since $O_\Delta(-z)=-O_\Delta(z)$, the same argument applies to $-O_\Delta(z)$. If both orbits were contained in $S_y$, then $z,-z\in S_y$, contradicting $S_y\cap(-S_y)=\emptyset$. Therefore $S_y$ contains either neither of the two orbits or exactly one of them.

The proof is complete.
\end{proof}

Suppose that all the eigenvalues of $\operatorname{Cay}(G,S)$ belong to $\ii\sqrt{\Delta}\Z$ for some $\Delta\in\{1,2,3\}$. By Lemma~\ref{lem:fibre-invariance}, the fibres satisfy \eqref{eq:fibre-properties}. When $\Delta=1$, it follows directly from \eqref{eq:counts} that $b_\alpha(y)$ is even for every $\alpha\in\widehat P$ and $y\in K$.
When $\Delta=2$, we have $p=2$ and $c=8$. Since $a$ is a power of $2$ divisible by $8$, we have $3\in H_2(a)$ and hence $3S_y=S_y$. Combining this with \eqref{nkconut} and \eqref{eq:root-multiplicities}, we have
$$
n_{\alpha,1}(y)=n_{\alpha,3}(y), \qquad n_{\alpha,5}(y)=n_{\alpha,7}(y).
$$
Hence, every $b_\alpha(y)$ is even for $\Delta=1,2$. It follows from the definition of $\kappa$ that $\kappa\ge1$ for $\Delta=1,2$, whereas $\kappa\ge0$ for $\Delta=3$. The following corollary characterizes PST when $\kappa$ attains the corresponding lower bound.

\begin{corollary}\label{cor:bottom}
Let $\Gamma=\operatorname{Cay}(G,S)$ be a nonempty oriented Cayley graph over a finite abelian group $G$. Suppose that all the eigenvalues of $\Gamma$ belong to $\ii\sqrt{\Delta}\Z$ for some $\Delta\in\{1,2,3\}$. Then the following statements hold.
\begin{enumerate}
\item[\rm (i)] 
For $\Delta=1$ and $p=2$, $\Gamma$ admits PST with $\kappa=1$ if and only if
\begin{equation}\label{bot1}
2\sum_{\substack{x\in S_0\\\operatorname{ord}(x)=4}}x \ne0, \qquad
2\sum_{\substack{x\in S_y\\\operatorname{ord}(x)=4}}x =0 \quad(y\ne0).
\end{equation}

\item[\rm (ii)] 
For $\Delta=2$ and $p=2$, $\Gamma$ admits PST with $\kappa=1$ if and only if
\begin{equation}\label{bot2}
\sum_{\substack{x\in S_0\\\operatorname{ord}(x)=8}}x \ne0, \qquad
\sum_{\substack{x\in S_y\\\operatorname{ord}(x)=8}}x =0 \quad(y\ne0).
\end{equation}

\item[\rm (iii)] 
For $\Delta=3$ and $p=3$, $\Gamma$ admits PST with $\kappa=0$ if and only if
\begin{equation}\label{bot3}
\sum_{\substack{x\in S_0\\\operatorname{ord}(x)=3}}x\ne0, \qquad
\sum_{\substack{x\in S_y\\\operatorname{ord}(x)=3}}x=0 \quad(y\ne0).
\end{equation}
\end{enumerate}
In each case, let
\begin{equation}\label{wp123}
w=\begin{cases}
2\sum_{\substack{x\in S_0\\\operatorname{ord}(x)=4}}x ,&\text{if}~\Delta=1,\\
\sum_{\substack{x\in S_0\\\operatorname{ord}(x)=8}}x ,&\text{if}~\Delta=2,\\
\sum_{\substack{x\in S_0\\\operatorname{ord}(x)=3}}x ,&\text{if}~\Delta=3.
\end{cases}
\end{equation}
If the corresponding condition in \eqref{bot1}-\eqref{bot3} holds, then $\Gamma$ admits PST from $0$ to $(-w,0)$ at time
$$
\tau=
\begin{cases}
\displaystyle\frac{\pi}{2\sqrt{\Delta}}, &\text{if}~\Delta=1,2,\\[6pt]
\displaystyle\frac{2\pi}{3\sqrt3}, &\text{if}~\Delta=3.
\end{cases}
$$
\end{corollary}

\begin{proof}
Since all the eigenvalues of $\Gamma$ belong to $\ii\sqrt{\Delta}\Z$ for some $\Delta\in\{1,2,3\}$, by Lemma~\ref{lem:fibre-invariance}, we have $c\mid n$ and \eqref{eq:fibre-properties}. And by Theorem~\ref{thm:fibre-selection}, each fibre $S_y$ is a union of scalar orbits as described in \eqref{SyOX}. Consider any such orbit $O_\Delta(z)\subseteq S_y$, and set $q=\operatorname{ord}(z)$. Then we have $c\mid q\mid a$ and \eqref{OH}.

Fix $\alpha\in\widehat P$ and an integer $k$ with $\gcd(k,c)=1$. Assume that there exists a $u_0\in H_\Delta(q)$ such that
$$
\alpha(u_0z)=\zeta_c^k.
$$
Since $u_0\in H_\Delta(q)\subseteq\mathbb Z_q^\times$, there exists an integer $j$ such that $ju_0\equiv1\pmod q$. Thus $ju_0z=z$, and $\gcd(j,c)=1$ since $c\mid q$. Consequently,
$$
\alpha(z)=\alpha(ju_0z)=\alpha(u_0z)^j=\zeta_c^{jk}.
$$
Since $\gcd(k,c)=1$, we have $\gcd(jk,c)=1$. It follows that $\operatorname{ord}(\alpha(z))=c$.

If
$$
\alpha(uz)=\alpha(u_0z),
$$
then we have
$$
\alpha(z)^{u-u_0}=1,
$$
which follows that
$$
u\equiv u_0\pmod c.
$$
Then we have
$$
u=u_0+jc,\qquad 0\le j\le (q/c-1).
$$
Notice that $\gcd(u,q)=1$ and $u\equiv u_0 \pmod c \in H_\Delta(q)$, we have
\begin{equation}\label{u0kc}
\{x\in O_\Delta(z):\alpha(x)=\zeta_c^k\}=\{(u_0+jc)z:0\le j<q/c\}\subseteq O_\Delta(z)\subseteq S_y.
\end{equation}
If $q>c$, then $p\mid q/c$ since $q$ and $c$ are powers of $p$. By Theorem \ref{thm:fibre-selection} and \eqref{u0kc}, we have
\begin{equation}\label{Symodp1}
|\{x\in S_y:\operatorname{ord}(x)> c,\ \alpha(x)=\zeta_{c}^{k} \}|\equiv 0 \pmod{p}.
\end{equation}
By \eqref{nkconut} and \eqref{Symodp1}, we get
\begin{equation}\label{Symodp}
n_{\alpha,k}(y)\equiv |\{x\in S_y:\operatorname{ord}(x)= c,\ \alpha(x)=\zeta_{c}^{k} \}| \pmod{p}.
\end{equation}

For $\Delta=1$, $c=4$ and $p=2$, by \eqref{nkconut}, \eqref{eq:counts} and \eqref{Symodp}, we have
\begin{equation}\label{Syxcount}
\begin{aligned}
\frac{b_\alpha(y)}2
&\equiv|\{x\in S_y: \alpha(x)\in\{i,-i\}\}|\\
&\equiv|\{x\in S_y:\operatorname{ord}(x)=4,\ \alpha(x)\in\{i,-i\} \}|+|\{x\in S_y:\operatorname{ord}(x)> 4,\ \alpha(x)\in\{i,-i\} \}|\\
&\equiv |\{x\in S_y:\operatorname{ord}(x)=4,\ \alpha(x)\in\{i,-i\} \}| \pmod{2}.\\
\end{aligned}
\end{equation}
For any $x\in S_y$ with $\operatorname{ord}(x)=4$, we have
\begin{equation}\label{alpha2x}
\begin{aligned}
\alpha(2x)=\alpha(x)^2=\begin{cases}
-1,&\alpha(x)\in\{i,-i\},\\
1,&\alpha(x)\in\{1,-1\}.
\end{cases}
\end{aligned}
\end{equation}
Combining \eqref{Syxcount} with \eqref{alpha2x}, we obtain
\begin{equation}\label{eq:bottom-character-one}
(-1)^{b_\alpha(y)/2}
=\prod_{\substack{x\in S_y\\\operatorname{ord}(x)=4}}\alpha(2x)
=\alpha\left(2\sum_{\substack{x\in S_y\\\operatorname{ord}(x)=4}}x\right).
\end{equation}

For $\Delta=2$, $c=8$ and $p=2$, we have $3\in H_\Delta(a)$ since $a$ is a power of $p$. Then by \eqref{nkconut} and \eqref{eq:root-multiplicities} we have
$$
n_{\alpha,1}(y)=n_{\alpha,3}(y), \qquad n_{\alpha,5}(y)=n_{\alpha,7}(y).
$$
Consequently, by \eqref{nkconut}, \eqref{eq:counts} and \eqref{Symodp}, we get
$$
\begin{aligned}
\frac{b_\alpha(y)}2
&=n_{\alpha,1}(y)-n_{\alpha,5}(y)\\
&\equiv |\{x\in S_y:\operatorname{ord}(x)=8,\ \alpha(x)\in\{\zeta_{8}^{1},\zeta_{8}^{5}\} \}| \pmod{2}.
\end{aligned}
$$
For any $x\in S_y$ with $\operatorname{ord}(x)=8$, by Theorem \ref{thm:fibre-selection}, we have
$$
O_\Delta(x)=\{x, 3x\}\subseteq S_y.
$$
Then we may write
$$
\{x\in S_y:\operatorname{ord}(x)=8\}=\bigcup_{j=1}^{l}\{x_j,3x_j\}.
$$
By \eqref{nkconut} and \eqref{Symodp}, we have
\begin{equation}\label{nay1}
\begin{aligned}
n_{\alpha,1}(y)
&\equiv |\{x\in S_y:\operatorname{ord}(x)=8,\ \alpha(x)=\zeta_{8}^{1} \}| \pmod2\\
&=|\{x_j :\alpha(x_j)=\zeta_{8}^{1} \}\cup \{3x_j :\alpha(x_j)=\zeta_{8}^{3} \}|\\
&=|\{j:1\le j\le l,\ \alpha(x_j)\in\{\zeta_8^{1},\zeta_8^3\}\}|.
\end{aligned}
\end{equation}
Similarly,
\begin{equation}\label{nay5}
n_{\alpha,5}(y)\equiv|\{j:1\le j\le l,\ \alpha(x_j)\in\{\zeta_8^5,\zeta_8^7\}\}| \pmod2.
\end{equation}
Since
$$
\alpha(x_j)\alpha(3x_j)=\alpha(x_j)^4
=
\begin{cases}
-1,
&\alpha(x_j)\in
\{\zeta_8^{1},\zeta_8^3,\zeta_8^5,\zeta_8^7\},\\
1,
&\alpha(x_j)\in\{1,i,-1,-i\},
\end{cases}
$$
by \eqref{nay1} and \eqref{nay5} we obtain
\begin{equation}\label{eq:bottom-character-two}
\begin{aligned}
(-1)^{b_\alpha(y)/2}
&=
(-1)^{n_{\alpha,1}(y)-n_{\alpha,5}(y)}\\
&=
(-1)^{
|\{j:1\le j\le l,\
\alpha(x_j)\in\{\zeta_8^{1},\zeta_8^3\}\}|
}
(-1)^{
|\{j:1\le j\le l,\
\alpha(x_j)\in\{\zeta_8^5,\zeta_8^7\}\}|
}\\
&=
\left(
\prod_{\substack{1\le j\le l\\
\alpha(x_j)\in\{\zeta_8^{1},\zeta_8^3\}}}
\alpha(x_j)\alpha(3x_j)
\right)
\left(
\prod_{\substack{1\le j\le l\\
\alpha(x_j)\in\{\zeta_8^5,\zeta_8^7\}}}
\alpha(x_j)\alpha(3x_j)
\right)\\
&=
\left(
\prod_{\substack{1\le j\le l\\
\alpha(x_j)\in\{\zeta_8^{1},\zeta_8^3,\zeta_8^5,\zeta_8^7\}}}
\alpha(x_j)\alpha(3x_j)
\right)
\left(
\prod_{\substack{1\le j\le l\\
\alpha(x_j)\in\{\zeta_8^0,\zeta_8^2,\zeta_8^4,\zeta_8^6\}}}
\alpha(x_j)\alpha(3x_j)
\right)\\
&=
\prod_{j=1}^{l}\alpha(x_j)\alpha(3x_j)\\
&=
\prod_{\substack{x\in S_y\\\operatorname{ord}(x)=8}}
\alpha(x)\\
&=
\alpha\left(
\sum_{\substack{x\in S_y\\\operatorname{ord}(x)=8}}x
\right).
\end{aligned}
\end{equation}

For $\Delta=3$, $c=3$ and $p=3$, by \eqref{nkconut}, \eqref{eq:counts} and \eqref{Symodp}, we obtain
\begin{equation}\label{eq:bottom-character-three}
\begin{aligned}
\zeta_3^{\,b_\alpha(y)}
&=
\zeta_3^{
|\{x\in S_y:\operatorname{ord}(x)=3,\ \alpha(x)=\zeta_3^{1}\}|
}
\left(\zeta_3^{-1}\right)^{
|\{x\in S_y:\operatorname{ord}(x)=3,\ \alpha(x)=\zeta_3^{-1}\}|
}\\
&=
\left(
\prod_{\substack{x\in S_y\\\operatorname{ord}(x)=3\\\alpha(x)=\zeta_3^{1}}}
\alpha(x)
\right)
\left(
\prod_{\substack{x\in S_y\\\operatorname{ord}(x)=3\\\alpha(x)=\zeta_3^{-1}}}
\alpha(x)
\right)
\left(
\prod_{\substack{x\in S_y\\\operatorname{ord}(x)=3\\\alpha(x)=\zeta_3^{0}}}
\alpha(x)
\right)\\
&=
\prod_{\substack{x\in S_y\\\operatorname{ord}(x)=3}}\alpha(x)\\
&=
\alpha\left(
\sum_{\substack{x\in S_y\\\operatorname{ord}(x)=3}}x
\right).
\end{aligned}
\end{equation}

As in the proof of Corollary \ref{cor:core}, if $\Gamma$ admits PST, then by \eqref{eq:noncentral}, we have
$$
p^{\kappa+1}\mid b_\alpha(y) \qquad(\alpha\in\widehat P,\ y\ne0),
$$
and there exists $\alpha_0 \in\widehat P$ such that
$$
p^{\kappa+1}\nmid b_{\alpha_0}(0).
$$

Suppose that $\Delta=1$ and $\nu_2(g)=1$. Then for each $\alpha\in\widehat P$ and $y\ne0$, we have $4\mid b_\alpha(y)$, whereas $4\nmid b_{\alpha_0}(0)$ for some $\alpha_0\in\widehat P$. Then by \eqref{eq:bottom-character-one}, we get
$$
\alpha\left(2\sum_{\substack{x\in S_y\\\operatorname{ord}(x)=4}}x\right)=(-1)^{b_\alpha(y)/2}=1, \qquad( \alpha\in\widehat P ,\ y\ne0),
$$
and
$$
\alpha_0\left(2\sum_{\substack{x\in S_0\\\operatorname{ord}(x)=4}}x\right)=(-1)^{b_{\alpha_0}(0)/2}=-1.
$$
This proves \eqref{bot1}.

The cases $\Delta=2$ and $\Delta=3$ follow similarly from \eqref{eq:bottom-character-two} and \eqref{eq:bottom-character-three}, respectively.

Conversely, suppose that the corresponding condition among \eqref{bot1}--\eqref{bot3} holds. By the definition of $w$ in \eqref{wp123}, we have
$$
\alpha(pw)=\alpha(w)^p=1
\qquad(\alpha\in\widehat P).
$$
Then we have $\ord(w)\mid p$. Since $p$ is prime and $w\neq 0$, it must be $\ord(w)=p$.

Choose $\alpha_0\in\widehat P$ such that $\alpha_0(w)\ne1$. By \eqref{eq:bottom-character-one}, \eqref{eq:bottom-character-two}, and \eqref{eq:bottom-character-three}, we have
$$
\begin{cases}
4\nmid b_{\alpha_0}(0),&\Delta=1,2,\\
3\nmid b_{\alpha_0}(0),&\Delta=3.
\end{cases}
$$
Since all $b_\alpha(y)$ are even when $\Delta=1,2$,
\eqref{eq:valuation} yields
$$
\kappa=\nu_p(g)=
\begin{cases}
1,&\Delta=1,2,\\
0,&\Delta=3.
\end{cases}
$$

Take $\ell =p$, which is an allowed order in each case. By \eqref{bot1}, \eqref{bot2}, \eqref{bot3}, \eqref{eq:bottom-character-one}, \eqref{eq:bottom-character-two} and \eqref{eq:bottom-character-three}, we have
$$
b_\alpha(y)\equiv0\pmod{\ell p^\kappa} \qquad(\alpha\in\widehat P,\ y\ne0),
$$
while
$$
\alpha(w)=\zeta_\ell ^{\,b_\alpha(0)/p^\kappa}
\qquad(\alpha\in\widehat P).
$$
Thus \eqref{eq:noncentral} and \eqref{eq:central} hold, with $\operatorname{ord}(w)=p=\ell $. Write $g=g_0p^\kappa$ and choose $r$ such that $rg_0\equiv 1 \pmod \ell $. By Theorem~\ref{thm:fibres} and Corollary \ref{cor:fibre-transfer}, we have
$$
U\left(\frac{2\pi}{\ell p^\kappa\sqrt{\Delta}}\right)
=U\left(g_0\frac{2\pi}{\ell g\sqrt{\Delta}}\right)
=T_{(-rg_0w,0)}
=T_{(-w,0)}.
$$
Hence, $\Gamma$ admits PST from $(0,0)$ to $(-w,0)$ at time
$$
\tau=\frac{2\pi}{\ell p^\kappa\sqrt{\Delta}}.
$$
\end{proof}

\section{Groups admitting connected oriented Cayley graphs with PST}\label{sec:existence}

Let $\Gamma=\operatorname{Cay}(G,S)$ be a connected oriented Cayley graph on a finite abelian group $G$. If $\Gamma$ admits PST, then by Corollary~\ref{lem:spectral}, the spectrum of $\Gamma$ lies in $\ii\sqrt{\Delta}\mathbb{Z}$ for some $\Delta\in\{1,2,3\}$. In this section, we characterize the finite abelian groups that support a connected oriented Cayley graph with PST in each spectral class of  Corollary \ref{lem:spectral}. Recall that $\operatorname{Cay}(G,S)$ is connected if and only if $\langle S\rangle=G$.

\begin{lemma}\label{lem:small-sylow}
Let $\Gamma=\operatorname{Cay}(G,S)$ be a connected oriented Cayley graph on a finite abelian group $G$. Suppose that $\Gamma$ admits PST, and has spectrum contained in $\ii\sqrt{\Delta}\Z$. Let $p$ and $c$ be as in Table~\ref{eq:galois-table}. Write $G=P\oplus K$, where $P$ is the Sylow $p$-subgroup of $G$. Then the following hold:
\begin{enumerate}
\item[\rm (i)]  If $P\cong\mathbb Z_c$, then $K=\{0\}$.
\item[\rm (ii)]  If $p=2$ and $P\cong\mathbb Z_c\oplus\mathbb Z_2$, then $K\ne\{0\}$.
\end{enumerate}
\end{lemma}
\begin{proof}
Suppose first that $P=\langle z\rangle\cong\mathbb Z_c$. By Theorem~\ref{thm:fibre-selection}, we have
$$
S_y\in\{\emptyset,O_\Delta(z),-O_\Delta(z)\} \qquad(y\in K).
$$
For the character $\alpha$ defined by $\alpha(z)=\zeta_c$, by \eqref{nkconut}, \eqref{eq:counts} and \eqref{OH} we get
\begin{equation}\label{balpha0}
b_\alpha(y)\in
\begin{cases}
\{0,\pm2\},&\Delta=1,2,\\
\{0,\pm1\},&\Delta=3.
\end{cases}
\end{equation}
For $\Delta=2$, $p=2$, we have $3\in H_\Delta(a)$ since $a$ is a power of $p$. By \eqref{nkconut} and \eqref{eq:root-multiplicities} we have
$$
n_{\alpha,1}(y)=n_{\alpha,3}(y), \qquad n_{\alpha,5}(y)=n_{\alpha,7}(y).
$$
Combining this with \eqref{eq:counts}, $b_\alpha(y)$ is always even for any $y\in K$ when $\Delta=1,2$. Since $S\ne\emptyset$, by \eqref{eq:valuation} and \eqref{balpha0} we have
$$
\kappa=\begin{cases}
1,&\Delta=1,2,\\
0,&\Delta=3.
\end{cases}
$$
Note that $p\mid \ell $ in Table~\ref{eq:galois-table}. Thus \eqref{eq:noncentral} requires $4\mid b_\alpha(y)$ when $\Delta=1,2$, and $3\mid b_\alpha(y)$ when $\Delta=3$, for every $y\ne0$. It follows from \eqref{balpha0} that $S_y=\emptyset$ for $y\neq 0$. Hence $S\subseteq P\oplus\{0\}$. Since $\operatorname{Cay}(G,S)$ is connected, $\langle S\rangle=G$, and therefore $K=\{0\}$.

For (ii),  we prove this by contradiction. Suppose that $K=\{0\}$. Write
$$
P=\langle z\rangle\oplus\langle h\rangle, \qquad \operatorname{ord}(z)=c, \qquad \operatorname{ord}(h)=2,
$$
where $c=4$ or $8$. It is easy to verify that the only cyclic subgroups of order $c$ in $P$ are $\langle z\rangle$ and $\langle z+h\rangle$. Since $\Gamma$ is connected, by Theorem~\ref{thm:fibre-selection} we have
\begin{equation}\label{Sve}
S=\varepsilon O_\Delta(z)\cup\delta O_\Delta(z+h), \qquad \varepsilon,\delta\in\{1,-1\}.
\end{equation}
From Table \ref{eq:galois-table}, we know that $u$ is always odd for any $u\in H_\Delta(a)$. Hence, \eqref{OX1} yields
$$
O_\Delta(z+h)=O_\Delta(z)+h.
$$
Combining this with $h=-h$ and \eqref{Sve} gives
\begin{equation}\label{S+h=S}
\begin{aligned}
S+h
&=\varepsilon O_\Delta(z+h)\cup\delta O_\Delta(z)\\
&=\varepsilon\delta
  \bigl(\varepsilon O_\Delta(z)\cup \delta O_\Delta(z+h)\bigr)\\
&=\varepsilon\delta S.
\end{aligned}
\end{equation}

By Proposition~\ref{prop:phase}, if $\Gamma$ admits PST from $0$ to $w(w\neq 0)$, then there exists a $\tau>0$ such that
$$
U(\tau)=T_w.
$$
Consider the following cases.

If $\varepsilon\delta=1$, then by \eqref{S+h=S}, we have $S+h=S$. It follows from \eqref{eq:babai-translation-expansion} that
$$
\begin{aligned}
A\mathbf e_h
&=\sum_{s\in S}\bigl(\mathbf e_{h-s}-\mathbf e_{h+s}\bigr)\\
&=\sum_{t\in S+h}\bigl(\mathbf e_{-t}-\mathbf e_{t}\bigr)\\
&=\sum_{t\in S}\bigl(\mathbf e_{-t}-\mathbf e_t\bigr)\\
&=A\mathbf e_0.
\end{aligned}
$$
Hence
$$
A(\mathbf e_0-\mathbf e_h)=0,
$$
and therefore
$$
\begin{aligned}
\mathbf e_0-\mathbf e_h=&U(\tau)(\mathbf e_0-\mathbf e_h)\\
&=T_w(\mathbf e_0-\mathbf e_h)\\
&=\mathbf e_w-\mathbf e_{w+h},
\end{aligned}
$$
which implies that $w=0$, a contradiction.

If $\varepsilon\delta=-1$, then by \eqref{S+h=S}, we have $S+h=-S$. By \eqref{eq:babai-translation-expansion}, we get
$$
A(\mathbf e_0+\mathbf e_h)=0,
$$
and
$$
\begin{aligned}
\mathbf e_0+\mathbf e_h&=U(\tau)(\mathbf e_0+\mathbf e_h)\\
&=T_w(\mathbf e_0+\mathbf e_h)\\
&=\mathbf e_w+\mathbf e_{w+h}.
\end{aligned}
$$
Thus $w\in\{0,h\}$. On the other hand, set $v=(c/2)z\neq h$. By Table \ref{eq:galois-table} and \eqref{OX1}, we get
\begin{equation}\label{c2E}
\begin{aligned}
\Delta=1:\quad
O_1(z)+v&=\{z\}+2z=\{3z\}=-O_1(z),\\
\Delta=2:\quad
O_2(z)+v&=\{z,3z\}+4z=\{5z,7z\}=-O_2(z).
\end{aligned}
\end{equation}
Since $O_\Delta(z+h)=O_\Delta(z)+h$ and $h=-h$, by \eqref{c2E}, we also have
\begin{equation}\label{Oeh}
O_\Delta(z+h)+v=-O_\Delta(z)+h=-O_\Delta(z+h).
\end{equation}
By \eqref{S+h=S}, \eqref{c2E} and \eqref{Oeh}, we obtain
$$
\begin{aligned}
S+v
&=\bigl(\varepsilon O_\Delta(z)+v\bigr)\cup\bigl(\delta O_\Delta(z+h)+v\bigr)\\
&=-\varepsilon O_\Delta(z)\cup\bigl(-\delta O_\Delta(z+h)\bigr)\\
&=-S.
\end{aligned}
$$
Hence $A\mathbf e_v=-A\mathbf e_0$, and we have
$$
\begin{aligned}
\mathbf e_0+\mathbf e_v&=U(\tau)(\mathbf e_0+\mathbf e_v)\\
&=T_w(\mathbf e_0+\mathbf e_v)\\
&=\mathbf e_w+\mathbf e_{w+v}.
\end{aligned}
$$
It follows that $w\in\{0,v\}$. Since $h\ne v$, we have
$$
w\in\{0,h\}\cap\{0,v\}=\{0\},
$$
a contradiction to $w\neq 0$. Therefore $K\ne\{0\}$.
\end{proof}

Recall that if $\Gamma=\Cay(G,S)$ admits PST, then all the eigenvalues of $\Gamma$ belong to $\ii\sqrt{\Delta}\Z$ with $\Delta\in\{1,2,3\}$. Fix $\Delta$ and write $G=P\oplus K$, where $P$ is the $p$-sylow subgroup associated with $\Delta$ in Table \ref{eq:galois-table}. By Lemma~\ref{lem:fibre-invariance}, we have $c\mid n$ and \eqref{eq:fibre-properties}. Since $n=ab$ and $c$ is a power of $p$ with $p\nmid b$, we obtain $c\mid a$. In the following, we discuss the two cases $a>c$ and $a=c$ separately to classify the finite abelian groups that support a connected oriented Cayley graph with PST.

\begin{lemma}\label{lem:connected-construction}
Let $G$ be a finite abelian group. Fix $\Delta\in\{1,2,3\}$, and let $p$ and $c$ be as in Table~\ref{eq:galois-table}. Write $G=P\oplus K$, where $P$ is the Sylow $p$-subgroup of $G$. Let $a=\operatorname{Exp}(P)$, and choose a decomposition
$$
P=\langle z\rangle\oplus Q,\qquad \operatorname{ord}(z)=a.
$$
In each of the following cases, there exists a connected oriented Cayley graph on $G$ with spectrum contained in $\ii\sqrt{\Delta}\Z$ that admits PST:
\begin{enumerate}
\item[\rm (i)]  $a>c$;
\item[\rm (ii)]  $a=c$ and $|Q|>2$;
\item[\rm (iii)]  $a=c$, $|Q|=2$, and $K\ne\{0\}$.
\end{enumerate}
\end{lemma}

\begin{proof} For a subset $X\subseteq P$, define
\begin{equation}\label{WTsum}
w(X)=\begin{cases}
\displaystyle 2\sum_{\substack{x\in X\\\operatorname{ord}(x)=c}}x,& \Delta=1,\\[8pt]
\displaystyle \sum_{\substack{x\in X\\\operatorname{ord}(x)=c}}x, & \Delta=2,3.
\end{cases}
\end{equation}
These are precisely the sums appearing in Corollary \ref{cor:bottom}. For an element $x$ of order $c$, from Table~\ref{eq:galois-table}, \eqref{OH} and \eqref{wp123}, we have
$$
w(O_\Delta(x))=
\begin{cases}
2x,&\Delta=1,\\
x+3x=4x,&\Delta=2,\\
x,&\Delta=3.
\end{cases}
$$
Thus,
\begin{equation}\label{OCPX}
w(O_\Delta(x))=\frac cp x.
\end{equation}
Set
\begin{equation}\label{TOQ}
T=O_\Delta(z)+Q=\{rz+u:r\in H_\Delta(a),\ u\in Q\}.
\end{equation}
Every element
$rz+u\in T$ has order
$$
\ord(rz+u)
=\operatorname{lcm}\bigl(\ord(rz),\ord(u)\bigr)
=a,
$$
since $r\in H_\Delta(a)$ and $P=\langle z\rangle\oplus Q$. Moreover, $O_\Delta(z)\cap(-O_\Delta(z))=\emptyset$. It follows from \eqref{TOQ} that
\begin{equation}\label{TTempty}
T\cap(-T)=\emptyset.
\end{equation}
Since $c\mid a$, $H_\Delta(a)$ is a subgroup of $\mathbb Z_a^\times$. Then for any $r\in H_\Delta(a)$, we have
$$
rH_\Delta(a)=H_\Delta(a),
$$
yielding $rO_\Delta(z)=O_\Delta(z)$. Together with \eqref{TOQ}, we get
\begin{equation}\label{Tinvant}
rT=T\quad(r\in H_\Delta(a)).
\end{equation}

Define
$$
S=\bigcup_{y\in K}(S_y\times\{y\}),
$$
where
\begin{equation}\label{SY0}
S_y=T\quad(y\ne0),\qquad
S_0=\begin{cases}\displaystyle
T\cup O_\Delta\!\left(\frac ac z\right), &a>c,\\[6pt]
T\setminus O_\Delta(z), &a=c.
\end{cases}
\end{equation}
By \eqref{TTempty} and \eqref{SY0}, we have
$$
S_y\cap(-S_y)=\emptyset\qquad(y\in K).
$$
From \eqref{SY0}, we have $S_{-y}=S_y$. This implies $S\cap(-S)=\emptyset$. Together with \eqref{Tinvant} and \eqref{SY0}, we have
$$
rS_y=S_y\quad(r\in H_\Delta(a)), \qquad S_{vy}=S_y\quad(v\in\mathbb Z_b^\times).
$$
Since $c\mid a\mid n$, Lemma~\ref{lem:fibre-invariance} shows that all eigenvalues of $\operatorname{Cay}(G,S)$ belong to $\ii\sqrt{\Delta}\mathbb Z$.

Suppose first that $a>c$. From \eqref{TOQ}, $T$ contains no elements of order $c$. Hence,
$$
w(S_y)=w(T)=0\quad(y\ne0).
$$
Note that $\ord\left(\frac ac z\right)=c$. By \eqref{OCPX} and \eqref{SY0}, we get
$$
w(S_0)=w\!\left(O_\Delta\!\left(\frac ac z\right)\right)
=\frac cp\frac ac z
=\frac ap z\ne0.
$$
Then we conclude from Corollary~\ref{cor:bottom} that $\operatorname{Cay}(G,S)$ admits PST.

Now suppose that $a=c$. By the definition of $H_\Delta(c)$ in Table \ref{eq:galois-table},  we have
$$
\begin{cases}
\displaystyle H_\Delta(a)=\{1\}, &\Delta=1,3\\[6pt]
\displaystyle H_\Delta(a)=\{1,3\},&\Delta=2.
\end{cases}
$$
Note that $\ord(rz+u)=a=c$ for any $rz+u\in T$. Combining this with \eqref{WTsum} and \eqref{TOQ}, we obtain
\begin{equation}\label{WTQ123}
w(T)=\begin{cases}
\displaystyle
2|Q|z+2\sum_{u\in Q}u, &\Delta=1,~c=4,~p=2,\\[6pt]
\displaystyle
4|Q|z+2\sum_{u\in Q}u, &\Delta=2,~c=8,~p=2,\\[6pt]
\displaystyle
|Q|z+\sum_{u\in Q}u, &\Delta=3~c=3,~p=3.
\end{cases}
\end{equation}
Since $Q$ is a nontrivial $p$-group, we have $p\mid |Q|$ and
\begin{equation}\label{sumw12}
\sum_{u\in Q}u=-\sum_{u\in Q}u, \qquad 2\sum_{u\in Q}u=0.
\end{equation}
In particular, if $\Delta=3$ and $p=3$, then the element $\sum_{u\in Q}u$ has odd order. Thus, \eqref{sumw12} gives
\begin{equation}\label{sumw3}
\sum_{u\in Q}u=0.
\end{equation}
Note that $\ord(z)=c$ and $p\mid |Q|$. By \eqref{WTQ123}, \eqref{sumw12} and \eqref{sumw3}, we have
$$
w(T)=0 \quad(\Delta=1,2,3).
$$
It follows from \eqref{SY0} that
$$
w(S_y)=0\quad(y\ne0),\qquad
w(S_0)=w(T)-w(O_\Delta(z))=-\frac cp z\ne0.
$$
Thus Corollary~\ref{cor:bottom} gives that $\operatorname{Cay}(G,S)$ admits PST.

It remains to prove connectedness. Note that $z,z+u\in T$ for every $u\in Q$. Hence
$$
u=(z+u)-z\in\langle T\rangle.
$$
Thus $\langle T\rangle$ contains both $\langle z\rangle$ and $Q$. Together with $P=\langle z\rangle\oplus Q$, we obtain
\begin{equation}\label{TgenP}
\langle T\rangle=P.
\end{equation}

By \eqref{SY0}, we have
$$
\bigcap_{y\in K}S_{y}\neq \emptyset.
$$
Let ${z}'\in \cap_{y\in K}S_{y}$. Then for any $y\in K$, we have
$$
(0,y)=({z}',y)-({z}',0)\in\langle S\rangle,
$$
which implies that
\begin{equation}\label{0KS}
\{0\}\times K\subseteq\langle S\rangle.
\end{equation}
Furthermore, for every $x\in S_y$, we get
\begin{equation}\label{xinS}
(x,0)=(x,y)-(0,y)\in\langle S\rangle.
\end{equation}
Consider the following cases.

If $a>c$, then by \eqref{SY0} we have $T\subseteq S_0$. Then we have, $T\times\{0\}\subseteq S$. It follows from \eqref{TgenP} that $P\times\{0\}\subseteq\langle S\rangle$. Together with \eqref{0KS}, we have $\langle S\rangle=G$.

If $a=c$ and $|Q|>2$, then for any $h\in Q$, we choose $u\in Q\setminus\{0,-h\}$. Thus, $u,u+h\ne0$. It follows from \eqref{SY0} that $z+u,z+u+h\in S_0$. Hence
$$
h=(z+u+h)-(z+u)\in\langle S_0\rangle.
$$
Thus $Q\subseteq\langle S_0\rangle$. Taking any nonzero $u'\in Q$, by \eqref{SY0}, we also obtain
$$
z=(z+u')-u'\in\langle S_0\rangle.
$$
Since $P=\langle z\rangle\oplus Q$, we get $\langle S_0\rangle=P$. Hence, $P\times\{0\}\subseteq\langle S\rangle$. Together with \eqref{0KS}, we have $\langle S\rangle=G$.

If $a=c$, $|Q|=2$, and $K\ne\{0\}$, then by \eqref{SY0}, we have $S_y=T$ for any nonzero $y\in K$. By \eqref{xinS} we also have $T\times\{0\}\subseteq \langle S\rangle$. Together with \eqref{TgenP} and \eqref{0KS}, we have $\langle S\rangle=G$.

The proof is complete.
\end{proof}

\begin{theorem}\label{thm:existence}
Let $G$ be a finite abelian group. Fix $\Delta\in\{1,2,3\}$, and let $p$ and $c$ be as in Table~\ref{eq:galois-table}. Write $G=P\oplus K$, where $P$ is the Sylow $p$-subgroup of $G$. There exists a connected oriented Cayley graph on $G$ admitting PST with all eigenvalues in $\ii\sqrt{\Delta}\mathbb Z$ if and only if $c\mid a$ and the corresponding condition in the following table holds:
\begin{equation}\label{eq:existence-table}
\begin{array}{c|c}
\text{Sylow subgroup }P & \text{condition on }K\\ \hline
P\cong\mathbb Z_c & K=\{0\}\\
p=2,\ P\cong\mathbb Z_c\oplus\mathbb Z_2 & K\ne\{0\}\\
\text{all other }P&\text{no further condition}.
\end{array}
\end{equation}
\end{theorem}

\begin{proof}
Suppose that there exists a connected oriented Cayley graph on $G$ admitting PST with all eigenvalues in $\ii\sqrt{\Delta}\mathbb Z$. By Theorem~\ref{thm:fibres}, we have $c\mid\operatorname{Exp}(G)$. Since $c$ is a power of $p$ and $p\nmid |K|$, it follows that $c\mid a$. The first two rows of \eqref{eq:existence-table} follow from Lemma~\ref{lem:small-sylow} (i) and (ii), respectively. This proves necessity.

Conversely, suppose that $c\mid a$ and \eqref{eq:existence-table} holds. Since $P$ is $p$-sylow subgroup of $G$, there exists an element $z$ of order $a$. Thus, $P$ can be written as $P=\langle z\rangle\oplus Q$. Consider the following cases.

If $a=c$, $\left|Q\right|=1$, then $P\cong\mathbb Z_c$. By \eqref{eq:existence-table}, we have $K=\{0\}$. Choose a generator $z$ of $P$ and set $S=O_\Delta(z)\times \{0\}$. Since $S\cap(-S)=\emptyset$ and $\langle S\rangle=G$, the graph $\operatorname{Cay}(G,S)$ is oriented and connected. Its only fibre is $S_0=O_\Delta(z)$, so \eqref{eq:fibre-properties} holds. By Lemma~\ref{lem:fibre-invariance}, all its eigenvalues belong to $\ii\sqrt{\Delta}\mathbb Z$. Moreover, by \eqref{WTsum} and \eqref{OCPX}, we have
$$
w(S_0)=w(O_\Delta(z))=\frac cp z\ne0,
$$
since $\ord(z)=a$. Thus, by Corollary~\ref{cor:bottom}, we conclude that $\operatorname{Cay}(G,S)$ with $S=O_\Delta(z)\times \{0\}$ admits PST.

If $a=c$, $\left|Q\right|=2$, then $p=2$ since $P$ is a $p$-sylow subgroup. Then we have $P\cong\mathbb Z_c\oplus\mathbb Z_2$. Note that \eqref{eq:existence-table} requires $K\ne\{0\}$. Then Lemma \ref{lem:connected-construction} (iii) applies.

If $a=c$, $\left|Q\right|>2$, then Lemma \ref{lem:connected-construction} (ii) applies without any restriction on $K$.

If $a>c$, then Lemma \ref{lem:connected-construction} (i) gives the required graph.

This proof is complete.
\end{proof}

\begin{example}\label{Last}
Let $G_0=\mathbb Z_4\oplus\mathbb Z_2$. By Theorem~\ref{thm:existence}, if a connected oriented Cayley graph on $G_0$ admits PST, then $c\mid\operatorname{Exp}(G_0)=4$. By Table \ref{eq:galois-table}, the only possible spectral class for PST is $\Delta=1$. In this class, $P=G_0$ and $K=\{0\}$. Hence, by the second row of \eqref{eq:existence-table}, no connected oriented Cayley graph on $G_0$ admits PST. We show that adjoining a factor $\mathbb Z_3$ yields a connected example.

Let $G=(\mathbb Z_4\oplus\mathbb Z_2)\oplus\mathbb Z_3$ and fix $\Delta=1$. Then $p=2$, $c=4$, and
$$
P=\mathbb Z_4\oplus\mathbb Z_2,\qquad K=\mathbb Z_3.
$$
Thus, $a=c=4$. Take
$$
z=(1,1),\qquad Q=\langle(0,1)\rangle=\{(0,0),(0,1)\}.
$$
Then $P=\langle z\rangle\oplus Q$, with $|Q|=2$ and $K\ne\{0\}$. Since $H_1(4)=\{1\}$, we have $O_1(z)=\{z\}$ and
$$
T=O_1(z)+Q=\{(1,1),(1,0)\}.
$$
Since $a=c$, equation~\eqref{SY0} gives
$$
S_0=T\setminus O_1(z)=\{(1,0)\},\qquad
S_1=S_2=T=\{(1,0),(1,1)\}.
$$
Let $S=\bigcup_{y\in K}(S_y\times\{y\})$. By the construction in Lemma~\ref{lem:connected-construction} (iii), $\operatorname{Cay}(G,S)$ is connected and oriented, and its spectrum lies in $\ii\mathbb Z$. Note that for each $y\in \mathbb Z_3$, every element in $S_y$ has order 4. We have
$$
2\sum_{x\in S_0}x=(2,0)\ne(0,0),\qquad
2\sum_{x\in S_y}x=(2,0)+(2,0)=(0,0)\quad(y=1,2).
$$
By Corollary~\ref{cor:bottom}, $\operatorname{Cay}(G,S)$ admits PST from $(0,0,0)$ to $(2,0,0)$ at time $\pi/2$.
\end{example}

\section{Conclusion}\label{sec:conclusion}

In this paper, we systematically study PST on oriented Cayley graphs over finite abelian groups. Combining the results of Chan et al. \cite{CPRS} with Theorem \ref{lem:spectral-involution}, we determine in Corollary \ref{lem:spectral} the admissible spectral cases and the corresponding orders of vertices admitting PST for oriented Cayley graphs over finite abelian groups. Based on the spectral characterization of oriented graphs by Godsil and Zhang \cite{GZ}, and decomposing the connection set into a union of fibres together with the Sylow decomposition of finite abelian groups, we derive necessary conditions on the connection set for the existence of PST. On this basis, we further characterize the fibre subsets of three classes of oriented Cayley graphs admitting PST, and we completely determine which finite abelian groups support a connected oriented Cayley graph with PST. Finally, we list several problems worthy of further investigation:

\begin{enumerate}
\item[\rm (i)]  \textbf{Non-abelian groups.} This paper considers the PST problem for oriented Cayley graphs over abelian groups, where the Sylow decomposition and character theory yield explicit algebraic criteria. For oriented Cayley graphs over non-abelian groups, whether the fibre decomposition and the associated spectral constraints remain applicable is an open problem.

\item[\rm (ii)]  \textbf{Transfer subsets of larger size.} For oriented Cayley graphs over abelian groups, Chan et al. proved that the size of a transfer set admitting PST is at most 4 \cite{CPRS}. A natural question that arises is whether oriented Cayley graphs over non-abelian groups can admit MST on a transfer set of size greater than 4.

\item[\rm (iii)]  \textbf{Weighted graphs.} Several characterizations of PST on weighted undirected graphs and weighted Cayley graphs have been established \cite{CaoFeng, WangFeng}, but a systematic criterion for weighted oriented graphs (especially weighted oriented Cayley graphs) has not yet been developed. Whether this framework can yield richer PST results remains an open question.
\end{enumerate}

\section*{Statements and Declarations}

\noindent \textbf{Competing interests}~~No potential competing interest was reported by the authors.

\medskip

\noindent \textbf{Data availability statements}~~Data sharing not applicable to this article as no datasets were generated or analysed during the current study.


\begin{thebibliography}{9}

	\small{

\bibitem{Ack2017}
E. Ackelsberg, Z. Brehm, A. Chan, J. Mundinger, et al., Quantum state transfer in coronas, Electron. J. Combin. 24 (2) (2017) Paper No. 2.24, 26 pp.

\bibitem{Acuaviva2023}
A. Acuaviva, A. Chan, S. Eldridge, C. Godsil, et al., State transfer in chiral quantum walks, Phil. Trans. R. Soc. A 383 (2306) (2025) 20240420.

\bibitem{Ang}
R. Angeles-Canul, R. Norton, M. Opperman, C. Paribello, et al., Perfect state transfer, integral circulants, and join of graphs, Quantum Inf. Comput. 10 (3) (2010) 325--342.

\bibitem{Babai1979}
L. Babai, Spectra of Cayley graphs, J. Comb. Theory, Ser. B 27 (2) (1979) 180--189.

\bibitem{Basi2009}
M.~Ba\v{s}i\'c, M. Petkovi\'c, Some classes of integral circulant graphs either allowing or not allowing perfect state transfer, Appl. Math. Lett. 22 (10) (2009) 1609--1615.

\bibitem{Basi2013}
M.~Ba\v{s}i\'c, Characterization of quantum circulant networks having perfect state transfer, Quantum Inf. Process. 12 (1) (2013) 345--364.

\bibitem{Came2014}
S. Cameron, S. Fehrenbach, L. Granger, O. Hennigh, et al., Universal state transfer on graphs, Linear Algebra Appl. 455 (2014) 115--142.

\bibitem{CaoFeng}
X. Cao, K. Feng, Y. Tan, Perfect State Transfer on Weighted Abelian Cayley Graphs, Chinese Ann. Math. Ser. B 42 (4) (2021) 625--642.

\bibitem{Cao2021}
X. Cao, K. Feng, Perfect state transfer on Cayley graphs over dihedral groups, Linear Multilinear Algebra 69 (2) (2021) 343--360.

\bibitem{CPRS}
A. Chan, V. Pantangi, A. Razafimahatratra, P. Sin, Perfect and multiple state transfer in oriented Cayley graphs, (2025) arXiv:2510.09873.

\bibitem{Chaves}
R. Chaves, B. Chagas, G. Coutinho,  Why and how to add direction to a quantum walk. Quantum Inf. Process, 22 (1) (2023) Paper No. 41.

\bibitem{Chen2024}
Q. Chen, C. Godsil, M. Sobchuk, H. Zhan, Hamiltonians of bipartite walks, Electron. J. Combin. 31 (4) (2024) Paper No. 4.10, 24 pp.

\bibitem{Cheung2011}
W.-C. Cheung, C. Godsil, Perfect state transfer in cubelike graphs, Linear Algebra Appl. 435 (10) (2011) 2468--2474.

\bibitem{Christandl2004}
M. Christandl, N. Datta, A. Ekert, A. J. Landahl, Perfect state transfer in quantum spin networks, Phys. Rev. Lett. 92 (18) (2004) 187902.

\bibitem{Conn2017}
E. Connelly, N. Grammel, M. Kraut, L. Serazo, et al., Universality in perfect state transfer, Linear Algebra Appl. 531 (2017) 516--532.

\bibitem{Coutinho2015}
G. Coutinho, C. Godsil, K. Guo, F. Vanhove, Perfect state transfer on distance-regular graphs and association schemes, Linear Algebra Appl. 478 (2015) 108--130.

\bibitem{God2020}
C. Godsil, S. Lato, Perfect state transfer on oriented graphs, Linear Algebra Appl. 604 (2020) 278--292.

\bibitem{God2012}
C. Godsil, S. Kirkland, S. Severini, J. Smith, Number-theoretic nature of communication in quantum spin systems, Phys. Rev. Lett. 109 (5) (2012) 050502.

\bibitem{GZ}
C. Godsil, X. Zhang, Oriented or signed Cayley graphs with all eigenvalues integer multiples of $\sqrt\Delta$, (2024) arXiv:2405.14140.

\bibitem{Kay}
A. Kay, Perfect, Efficient, State Transfer and its Application as a Constructive Tool. Int. J. Quantum Inf. 8 (2010) 641--676.

\bibitem{Pal2016}
H. Pal, B. Bhattacharjya, Perfect state transfer on NEPS of the path on three vertices, Discrete Math. 339 (2) (2016) 831--838.

\bibitem{song}
X. Song, Quantum state transfer on integral oriented circulant graphs, Appl. Math. Comput. 464 (2024) Paper No. 128391, 11 pp.

\bibitem{Tan2019}
Y. Tan, K. Feng, X. Cao, Perfect state transfer on abelian Cayley graphs, Linear Algebra Appl. 563 (2019) 331--352.

\bibitem{WangFeng}
S. Wang, T. Feng, Perfect state transfer on weighted bi-Cayley graphs over abelian groups. Appl. Math. Comput. 451 (2023) Paper No. 128006.

}
\end{thebibliography}
\end{document}